\documentclass[11pt,a4paper]{article}
\usepackage[T1]{fontenc}
\usepackage{lmodern,amsmath,amssymb,amsthm,mathtools}
\usepackage[left=27mm,right=27mm,top=25mm,bottom=26mm,footskip=12mm]{geometry}
\usepackage{microtype}
\usepackage[hidelinks]{hyperref}

\numberwithin{equation}{section}
\newtheorem{theorem}{Theorem}[section]
\newtheorem{proposition}[theorem]{Proposition}
\newtheorem{lemma}[theorem]{Lemma}
\makeatletter
\renewenvironment{proof}[1][\proofname]{\par\pushQED{\qed}\normalfont
  \topsep6\p@\@plus6\p@\relax\trivlist\item[\hskip\labelsep
  \bfseries #1\@addpunct{.}]\ignorespaces}{\popQED\endtrivlist\@endpefalse}
\makeatother
\newcommand{\firststep}{\par\smallskip\noindent\textbf{Step~1.}\nobreakspace}
\newcommand{\step}[1]{\par{\setlength{\smallskipamount}{0.2cm}\smallskip}\noindent\textbf{Step~#1.}\nobreakspace}
\DeclareMathOperator{\Vol}{Vol}
\DeclareMathOperator{\divg}{div}
\DeclareMathOperator{\spt}{spt}
\DeclareMathOperator{\Int}{int}
\DeclareMathOperator{\diam}{diam}
\DeclareMathOperator{\dist}{dist}
\DeclareMathOperator{\tr}{tr}
\DeclareMathOperator{\proj}{proj}
\newcommand{\dd}{\,\mathrm d}
\newcommand{\R}{\mathbb R}
\newcommand{\Sp}{\mathbb S}
\newcommand{\Hyp}{\mathbb H}
\newcommand{\II}{\mathrm{II}}
\newcommand{\PP}{\mathcal P}
\newcommand{\HH}{\mathcal H}
\newcommand{\one}{\mathbf 1}
\newcommand{\eps}{\varepsilon}
\title{Sharp Minkowski inequalities in hyperbolic three-space\\
and the three-dimensional hemisphere}
\author{Hongyu Chen\thanks{School of Mathematics, Sichuan University,
Chengdu 610064, China. Email \href{mailto:hongyu.chern@gmail.com}{\texttt{hongyu.chern@gmail.com}}.}
\qquad Li Ma\thanks{Corresponding author. School of Mathematics and Physics,
University of Science and Technology Beijing, Beijing 100083, China.
Email \href{mailto:nuslma@126.com}{\texttt{nuslma@126.com}}.}}
\date{December 2026}
\begin{document}
\maketitle
\vspace{-2em}
\begin{abstract}
For nonempty smooth open sets compactly contained in hyperbolic three-space
or in an open hemisphere of the unit three-sphere, we prove the sharp
logarithmic and quadratic Minkowski inequalities, respectively, for
total absolute mean curvature. Equality characterizes geodesic balls.
In hyperbolic space we compare plane sections of enclosures and estimate
the circumradius by a one-dimensional obstacle problem. In the hemisphere
we combine a family of perimeter minimization problems with a diameter
bound obtained by spherical symmetrization.
\end{abstract}



\tableofcontents{}

\section{Introduction}

The Minkowski inequality for a convex surface relates its total mean
curvature to its area. In hyperbolic space the corresponding
logarithmic inequality also involves the enclosed volume. We consider
both this inequality and its spherical counterpart for boundaries on
which the mean curvature may change sign.

Let $\Hyp^3$ have sectional curvature $-1$, and let
$\Sp^3_+=\{x\in\Sp^3:x_4>0\}$ be the open upper hemisphere of the unit
three-sphere. In either space let $\Omega$ be a nonempty open set whose
closure is a compact smooth three-manifold with boundary
$S=\partial\Omega=\partial\overline\Omega$. For the outward unit normal
$\nu$ set $\II(v,w)=\langle\nabla_v\nu,w\rangle$ and
$$
 H=\tr\II=\kappa_1+\kappa_2,\qquad A=|S|,\qquad
 V=\Vol(\Omega),\qquad M=\int_S |H|\dd A .
$$
The boundary may be disconnected and its components may have arbitrary genus.

For the hyperbolic space $\Hyp^3$, we have the Minkowski inequality for any closed surface $S$ as above.
\begin{theorem}\label{th:hyp}
Let $\Omega\Subset\Hyp^3$ be as above. Then
\begin{equation}\label{eq:target}
 M\ge4V+4\pi\log\left(1+\frac{2A+M}{4\pi}\right).
\end{equation}
Equality holds if and only if $\Omega$ is a geodesic ball.
\end{theorem}

For the open hemisphere $\Sp^3_+$, we have the corresponding Minkowski inequality below.
\begin{theorem}\label{th:sph}
Let $\Omega\Subset\Sp^3_+$ be as above. Then
\begin{equation}\label{eq:main}
 M^2+4A^2\ge16\pi A .
\end{equation}
Equality holds if and only if $\Omega$ is a geodesic ball.
\end{theorem}

For a hyperbolic ball of radius $\rho$,
$$
 A=4\pi\sinh^2\rho,\qquad V=\pi(\sinh(2\rho)-2\rho),\qquad
 M=4\pi\sinh(2\rho).
$$
Thus the logarithm in \eqref{eq:target} equals $2\rho$. For a spherical
ball of radius $\rho<\frac{\pi}{2}$ one has $A=4\pi\sin^2\rho$ and
$M=4\pi\sin(2\rho)$. In particular the nontrivial range of the
spherical bound is $0<A<4\pi$, where it reads $M\ge2\sqrt{A(4\pi-A)}$.

Nat\'ario~\cite{Nat} used outer parallel surfaces and isoperimetry to
prove both inequalities for smooth convex bodies, including rigidity
in the spherical case. For the sphere he credits Knothe with the first
proof and traces the parallel surface argument to Santal\'o. See also
Wei and Xiong~\cite[Theorem 1.3 and (1-8)]{WX} for the spherical
inequality. For horospherically convex surfaces, Vargas Pallete and
Viana~\cite{VPV} used the $W$-volume to prove \eqref{eq:target}
with $\int_S H\dd A$ in place of $M$, including the equality case. Wei~\cite{Wei} proved the hyperbolic
inequality with rigidity by a curvature flow. For general smooth
domains with connected boundary, Harvie~\cite[Theorem 1.2]{Har}
obtained hyperbolic Minkowski inequalities by weak inverse mean curvature
flow. They estimate the integral of $|H|\cosh s$, where $s$ is distance
from a fixed point, in terms of the strictly minimizing hull. In
\eqref{eq:target} both $M$ and $A$ are unweighted integrals on $S$.

In Euclidean three-space, Li and Li~\cite{LL} proved
$$
 M^2-16\pi A\ge\left(\int_S H^-\dd A\right)^2,\qquad H^-=\max\{-H,0\},
$$
with each component oriented by the outward normal of its bounded side.
Fogagnolo and Mazzieri~\cite{FM} and Luo and Wei~\cite{LW} proved
$M^2\ge16\pi A$ by comparing enclosing surfaces. Their proofs use
Topping's mean width estimate~\cite{Top} and the first variation under
dilations.

For a nonconvex boundary the outer normal geodesics can intersect
before the parallel surface comparison is complete. Passing to a
perimeter minimizer avoids these intersections locally, but may decrease
the area. In Euclidean space the dilation field has constant tangential
divergence, so the first variation measures this area difference
directly. The corresponding fields in the two curved spaces have
position-dependent divergence.

In $\Hyp^3$ let $\Omega$ be connected and take an enclosure minimizing
perimeter. The Euler characteristics of its plane sections enter the
integral of the mean curvature, but a section may have holes. In
Euclidean space Topping~\cite[Corollary 2.6 and Lemma 2.7]{Top} uses
Spadaro's mean-convex hull~\cite{Spadaro} to fill holes in plane
sections and compare total mean curvatures. In $\Hyp^3$ we successively add slabs
foliated by totally geodesic disks to the obstacle. Every component of
a transverse section of the limiting enclosure is a disk. This allows
us to compare the original minimizer with the convex hull for the
integral of $H$ minus twice the volume.

Truncating the minimizer by concentric balls controls the area loss at
the cost of a factor $\sinh R$, where $R$ is the circumradius. To
absorb this factor we prove that every smooth convex body $K$ containing
$\Omega$ satisfies
$$
 \int_{\partial K}H_K\dd A-4\Vol(K)\ge4\pi R.
$$
The left hand side is $-4$ times the $W$-volume in our curvature
convention. We derive the conformal energy formula directly on the
sphere at infinity and solve a one-dimensional obstacle problem along
its meridians. For an analogous conformal change formula on projective
surfaces of genus at least two, see Bridgeman and
Bromberg~\cite[Theorem 2.8]{BB}.

In the sphere suppose $S$ is connected and $A<4\pi$. Let $T$ be
the supremum of the $t>0$ for which the $t$-neighborhood of $\Omega$
lies in a set of volume at most $\pi^2$ and perimeter less than
$4\pi$. With $r=\frac{\pi}{2}-T$, the bound we prove is
$$
 M\ge(4\pi-A)\tan r+A\cot r .
$$
The right hand side is tangent to $2\sqrt{A(4\pi-A)}$ at
$A=4\pi\sin^2r$. We minimize perimeter plus a varying multiple of volume
above each neighborhood. Local parallel surfaces of the minimizers
supply the tangent bound for the initial enclosure. To recover the
area of $S$ we use two first variations and, for $r<\frac{\pi}{4}$,
the estimate
$$
 \sin^2\left(\frac{\diam\overline\Omega}{2}\right)
 \le\frac{3}{2}\sin^2r .
$$
After symmetrization the obstacle contains a neighborhood of a diameter
segment. Integrating a one-form along the meridian of an enclosure
relates the diameter to the area of the enclosing surface. The perimeter threshold
$4\pi$ then gives the estimate above.

The plan of the paper is below. In Section~\ref{sec:common} we treat regularity and enclosing balls.
In Sections~\ref{sec:fill}--\ref{sec:planes} we give the hyperbolic filling
and section arguments. In Sections~\ref{sec:convex}--\ref{sec:htransfer}
we establish the convex estimates and prove Theorem~\ref{th:hyp}.
In Sections~\ref{sec:hull} and~\ref{sec:parallel} we treat the spherical
minimizers. We compare areas in Section~\ref{sec:field}.
In Sections~\ref{sec:meridian}--\ref{sec:diam} we establish the diameter
bound. In Section~\ref{sec:conclusion} we prove Theorem~\ref{th:sph}.

\section{Perimeter minimizers above an obstacle}\label{sec:common}

We write $P(E;U)$ for the perimeter in $U$ and $P(E)$ for the total
perimeter, taken in $\Sp^3$ also when the initial set lies in a
hemisphere. Inclusions of measurable sets are modulo null sets until a
representative is specified. We use the compactness, trace, coarea and
Gauss--Green theorems for sets of finite perimeter~\cite{Maggi}, in
charts with the Riemannian densities.

For a smooth obstacle and pure area minimization, the regularity we
need is given by Huisken and Ilmanen~\cite[Regularity Theorem 1.3(iii)]{HI}.
The obstacles in the spherical problem need only satisfy an interior
ball condition. We give the graph estimate separately from the argument
that produces the graph, since in the hyperbolic problem we will also
apply it to a limit of minimizers.

\begin{lemma}\label{lem:common}
Let $O$ be a union of open balls of radius $\eps\in(0,\frac{\pi}{2})$
in $\Hyp^3$ or $\Sp^3$. Let $E\supset O$ have locally finite perimeter.
Fix $\lambda\ge0$. Assume one of the following in an open set $U$.
\begin{enumerate}
\item[(i)] $E$ locally minimizes perimeter plus
$\lambda$ times volume among supersets of $O$.
\item[(ii)] $E$ has a one-sided $C^{1,\gamma}$ boundary for some
$0<\gamma<1$ and weak mean curvature $-\lambda$ off $\overline O$.
For each open $U'\Subset U$ there is a constant $C_{U'}$ such that
every smooth vector field $X$ compactly supported in $U'$ satisfies
$$
 \left|\int_{\partial E\cap U'}\divg_{\partial E}X\dd A\right|
 \le C_{U'}\int_{\partial E\cap U'}|X|\dd A .
$$
\end{enumerate}
In $U$ the density-one representative is open and contains $O\cap U$.
Its boundary is embedded and $C^{1,1}$, and is smooth with $H_E=-\lambda$
off $\overline O$. At contacts with a smooth part of $\partial O$,
$H_E=H_O$ almost everywhere.
\end{lemma}

\begin{proof} We divide the proof into four steps.
In (i) we first obtain $C^{1,\gamma}$ graphs. The last two steps
apply in both cases.

\firststep
In (i) fix a ball $B_0\Subset U$ small enough for the minimizing
property, and let $G$ be any set of locally finite perimeter with
$G\triangle E\Subset B_0$. For an obstacle ball $B$, denote by $s$
the distance from its center.
Use the field $\frac{\nabla\cosh s}{\sinh\eps}$ in hyperbolic space and
$-\frac{\nabla\cos s}{\sin\eps}$ on the sphere. Each has length at most one in
$B$, agrees with the outward normal on $\partial B$, and has divergence
at most $c_\eps$, where $c_\eps=3\coth\eps$ or $\frac{3}{\sin\eps}$,
respectively. Gauss--Green and submodularity give
$$
 P(G\cup B;W)-P(G;W)\le P(B)-P(G\cap B)
 \le c_\eps\Vol(B\setminus G).
$$
Here $W$ is any bounded open set containing $\overline B\cup\overline B_0$. Add the balls of a countable subcover of $O$ successively.
The successive volume increments sum to $\Vol(O\setminus G)$. All additions
lie in $O\setminus G\subset E\setminus G\Subset B_0$ up to null sets,
so the differences can equally be computed in $B_0$. Lower
semicontinuity gives the estimate with $O$ in place of $B$.
Since $G\cup O$ is admissible and
$\Vol((G\cup O)\setminus E)=\Vol(G\setminus E)$, we obtain
\begin{equation}\label{eq:quasi}
 P(E;B_0)-P(G;B_0)\le c_\eps\Vol(E\setminus G)+\lambda\Vol(G\setminus E)
 \le \Lambda\Vol(E\triangle G),\qquad
\end{equation}
where $ \Lambda=\max\{c_\eps,\lambda\}$.

\step{2}
We pass to Euclidean perimeter in a conformal chart
$\Psi:W\subset\R^3\to U$ with $\Psi^*g=a^2g_{\rm e}$. Take $W$ relatively
compact in the chart so that its image lies in a comparison ball.
We identify sets in the chart with their preimages. Given
$E\triangle G\Subset W$, set
$$
 0<\tau<\inf_W a^2,\qquad \theta=\frac{\tau}{a^2},\qquad
 w=(1-\theta)\one_E+\theta\one_G.
$$
Replace $E$ in $W$ by $\{w>s\}$ for $0<s<1$. The sets agree near
$\partial W$. Integrating \eqref{eq:quasi} and using coarea, we obtain
$$
 \int_W a^2\dd|D\one_E|
 \le \int_W a^2\dd|Dw|+\Lambda\int_{E\triangle G}a^3\theta\dd x.
$$
The product rule gives
$|Dw|\le(1-\theta)|D\one_E|+\theta|D\one_G|+\one_{E\triangle G}|D\theta|\dd x$.
Subtracting the common term and dividing by $\tau$ gives
$$
 P_{\rm e}(E,W)\le P_{\rm e}(G,W)
 +\int_{E\triangle G}(|D\log a^2|+\Lambda a)\dd x .
$$
With $\Lambda'$ a positive upper bound for the integrand and
$r_0\Lambda'\le1$, this is $(\Lambda',r_0)$-perimeter minimality on
balls compactly contained in $W$.

 The support of perimeter is the boundary of the density-one
representative. Indeed, off the support the indicator is locally constant
almost everywhere, while every ball centered on the support contains
positive volumes of both phases. By~\cite[Theorems 21.11, 26.5 and 28.1]{Maggi}
the boundary in dimension three has no singularities and is locally a
$C^{1,\gamma}$ graph for $0<\gamma<\frac{1}{2}$. The indicator is constant
almost everywhere on each side, with different values on the two sides.
Graph points have density $\frac{1}{2}$. The density-one representative
therefore occupies exactly the open side of each graph and contains
$O\cap U$ pointwise. This description also holds in (ii).

\step{3}
For either assertion write the graph as $z=v(y)$ in the chart, with
$E$ below it. In the minimizing case, vertical variations $v+s\zeta$
of both signs in \eqref{eq:quasi} give
$$
 \left|\int\left(a^2\frac{Dv\cdot D\zeta}{\sqrt{1+|Dv|^2}}
       +2a\,\partial_z a\sqrt{1+|Dv|^2}\,\zeta\right)\dd y\right|
 \le\Lambda\int a^3|\zeta|\dd y,
$$
where $a$ and its derivatives are evaluated at $(y,v(y))$.
In (ii), take $U'=\Psi(W)\Subset U$ and test the first variation with
$\zeta(y)\partial_z$ cut off away from the graph. Its absolute value
is bounded by $C_{U'}\int a^3\sqrt{1+|Dv|^2}\,|\zeta|\dd y$.
Absorb the bounded slope factor into $\Lambda$.
In either case the signed distribution in the preceding display is
represented by $-a^3g_0$ with $|g_0|\le\Lambda$.
With $\mathcal F(p)=\frac{p}{\sqrt{1+|p|^2}}$, the product rule
gives
$$
 \divg\mathcal F(Dv)=f=
 \frac{2(\partial_z a-D_y a\cdot Dv)}{a\sqrt{1+|Dv|^2}}+a g_0,
 \qquad |g_0|\le\Lambda .
$$
Here $D_y a$ is the partial gradient at fixed $z$. Off $\overline O$,
the first variation in (i) is $-\lambda\int a^3\zeta\dd y$, since
both signs are admissible. In (ii) the same formula follows from the
weak curvature assumption. Hence $g_0=\lambda$ there and $f$ has a
$C^\gamma$ bound up to the edge of the free set, from the free side.

On a disk compactly contained in the free set put
$v_s(y)=\frac{v(y+se_i)-v(y)}{s}$ for small $s\ne0$. Then
\begin{align*}
 \divg(B_s Dv_s)&=\divg\left(e_i\int_0^1 f(y+\tau s e_i)\dd\tau\right),\\
 B_s(y)&=\int_0^1 D\mathcal F\big((1-\tau)Dv(y)+\tau Dv(y+se_i)\big)\dd\tau .
\end{align*}
On a disk with $|Dv|\le K$ the eigenvalues of $B_s$ lie between
$(1+K^2)^{-\frac{3}{2}}$ and one. The coefficients and the vector on
the right have uniform $C^\gamma$ bounds, and $|v_s|\le K$.
The interior estimates of~\cite[Theorem 8.32]{GT} give uniform
$C^{1,\gamma}$ bounds on smaller disks. Passing to the limit in the
difference quotients gives $v\in C^{2,\gamma}$ there. Differentiating
the equation and iterating gives smoothness.

\step{4}
At any contact point there is an interior tangent ball of radius $\eps$.
To see this, approach the point through $O$ and pass to a convergent
subsequence of centers of balls containing the chosen points. Every
point of the limiting open ball belongs to all sufficiently late balls.
The limiting sphere passes through the contact point and is tangent to
the graph. Its signed distance function is smooth near the point and
its vertical derivative there has absolute value
$\frac{a}{\sqrt{1+|Dv|^2}}$. Thus these spheres give lower supports with
uniform second derivative bounds on smaller charts. At a contact point
with base coordinate $y_0$, write $T_{y_0}v$ for the affine tangent function.
On a fixed smaller chart the radii and constants can be chosen
uniformly in $y_0$. They depend only on $\eps$, the chart and its
interior margin, the $C^{1,\gamma}$ norm of the graph, the curvature
bound in the variation estimate and $\lambda$. Thus
$$
 v\ge L_{y_0}=T_{y_0}v-C|y-y_0|^2,\qquad w=v-L_{y_0}\ge0,\quad w(y_0)=0.
$$
Now
$$
 \divg(BDw)=f-\divg\mathcal F(DL_{y_0}),\qquad
 B=\int_0^1D\mathcal F(DL_{y_0}+\theta Dw)\dd\theta .
$$
The same slope bound, enlarged for $DL_{y_0}$, gives uniform ellipticity.
The source is bounded. On $B_{4s}(y_0)$, rescale to radius four, so that
the source is multiplied by $s^2$. The local supremum estimate followed
by weak Harnack~\cite[Theorems 8.17 and 8.18]{GT} in dimension two gives
\begin{align*}
 \sup_{B_s(y_0)}w
 &\le C\left(\left(\frac{1}{|B_{2s}|}\int_{B_{2s}(y_0)}w^2\dd y\right)^{\frac{1}{2}}
         +s^2\right)\\
 &\le C'\left(\inf_{B_s(y_0)} w+s^2\right)=C's^2 .
\end{align*}
The constants may change with the same dependencies. In particular
\begin{equation}\label{eq:quadratic}
 \sup_{B_s(y_0)}|v-T_{y_0}v|\le Cs^2 .
\end{equation}

Let $y$ be a free point at small distance $s$ from a nearest projected
contact $y_0$. On $B_{\frac{1}{2}}(0)$ set
$$
 v^{(s)}(z)=\frac{(v-T_{y_0}v)(y+sz)}{s^2}.
$$
Estimate \eqref{eq:quadratic} at radius $2s$ bounds $v^{(s)}$.
Its equation is
$D\mathcal F(Dv(y+sz)):D^2v^{(s)}(z)=f(y+sz)$, with uniform
ellipticity and $C^\gamma$ bounds independent of $s$. Hence
$|D^2v(y)|\le C$ by~\cite[Corollary 6.3]{GT}. Away from the contact
set use ordinary interior estimates.

For contacts $y_0,y_1$ a distance $s$ apart, \eqref{eq:quadratic}
bounds $|T_{y_0}v-T_{y_1}v|$ by $Cs^2$ on $B_s(y_0)$, so the slopes
differ by at most $Cs$. On a short segment use this estimate between
the first and last contacts and integrate the Hessian bound on the
remaining intervals. This proves $v\in C^{1,1}$. At smooth contacts
the outer normals coincide.
By locality of weak derivatives, the two graph functions have equal
first and second derivatives almost everywhere on their coincidence set.
\end{proof}

\subsection{Contact directions of an enclosing ball}

For a compact set of positive diameter we let $o$ be the center of a
smallest enclosing ball and $R$ its radius. Such a ball exists by
properness. In the spherical case we take the set in an open hemisphere,
so $R<\frac{\pi}{2}$.
The convex hull of the unit directions from $o$ to the contact points
contains the origin of the tangent space. Otherwise strict separation
gives a vector with uniformly positive scalar product with them. Moving the center in this direction decreases the
distances uniformly near the contacts by the first variation of distance.
Away from those contacts there is a uniform margin. By Carath\'eodory's
theorem there are distinct contact directions $e_i$ and weights $\omega_i$
with
\begin{equation}\label{eq:balance}
 2\le N\le4,\qquad \omega_i>0,\qquad
 \sum_{i=1}^N\omega_i=1,\qquad \sum_{i=1}^N\omega_i e_i=0 .
\end{equation}
In the spherical case let $2d$ be the diameter of the set. Squaring
the last sum and using $\sum_i\omega_i^2\ge\frac{1}{4}$ shows that some
$e_i\cdot e_j\le-\frac{1}{3}$ for $i\ne j$. The points
$y_i=\cos R\,o+\sin R\,e_i$ have chordal distances at most $2\sin d$.
Thus
\begin{equation}\label{eq:jung}
 \sin^2 R\le\frac{3}{2}\sin^2 d .
\end{equation}

\section{Filling plane sections in hyperbolic space}\label{sec:fill}

Assume for now that $\Omega\Subset\Hyp^3$ is connected. Write $C$ for
its closed geodesic convex hull. In the Klein model, geodesic planes
are affine sections of the unit ball and $C$ is a compact Euclidean
convex body with interior. In particular it has finite perimeter.
Fix an open geodesic ball $B$ containing $C$ compactly.

\subsection{The largest perimeter minimizer}

For each measurable $F\subset C$ let $E(F)$ maximize volume among
the minimizers of $P(E)$ subject to $F\subset E\subset B$. The
competitor $C$, compactness in $BV$ and lower semicontinuity give both
extrema. If $F_1\subset F_2$ and $E_1,E_2$ are the respective choices,
$$
 P(E_1)+P(E_2)\le P(E_1\cap E_2)+P(E_1\cup E_2)\le P(E_1)+P(E_2).
$$
Here $E_1\cap E_2$ and $E_1\cup E_2$ are admissible for $F_1$ and
$F_2$, respectively. The second inequality is submodularity.
The union minimizes for $F_2$, so $E_1\subset E_2$. In particular the
choice $E(F)$ is unique, and any $E(F)\subset G\subset B$ with
$P(G)\le P(E(F))$ agrees with $E(F)$.

In fact $E(F)\subset C$. Let $z$ be signed distance to a geodesic plane
with $C$ strictly on the negative side. Then $|\nabla z|=1$ and
$\Delta z=2\tanh z$. For $E=E(F)$ and almost every $t>0$, the trace
formula and Gauss--Green give
\begin{align*}
 0\le P(E\cap\{z<t\})-P(E)
 &=\HH^2(E\cap\{z=t\})-P(E;\{z>t\})\\
 &\le-\int_{E\cap\{z>t\}}2\tanh z\dd V .
\end{align*}
The last integral must vanish. Letting $t\downarrow0$ through such
levels gives $\Vol(E\cap\{z>0\})=0$. Separation in the Klein model
and second countability give a countable cover of $\Hyp^3\setminus C$
by these positive half-spaces.

For a measurable set $G$ let $G^\circ_{\rm m}$ consist of the points
having a neighborhood in which $G$ has full measure. This open set
respects inclusion modulo null sets, since every ball of full
$G$-measure is of full measure in any larger set. For a regular minimizer it agrees
with the open representative of Lemma~\ref{lem:common}. A smooth
relatively compact domain is a union of balls of a common small radius,
by the interior ball property in a collar and by using balls centered
at the remaining points. Thus $E_0=E(\Omega)$ has $C^{1,1}$ boundary
$S^*$, smooth and minimal off $S$. Here and below
$H^*=H_{E_0}$. The first variation for a nonnegative normal speed
$\phi$ gives $\int_{S^*}H^*\phi\dd A\ge0$. Such variations can be
made by outward normal graphs in a tube. Thus $H^*\ge0$ almost
everywhere, and $H^*=H$ almost everywhere on $S^*\cap S$.
Write
$$
 A^*=|S^*|,\qquad V^*=\Vol(E_0),\qquad M^*=\int_{S^*}H^*\dd A .
$$

\subsection{Adding a slab}

Suppose that $E_j$ is obtained with obstacle $\Omega$ together with
finitely many closed slabs, all compactly contained in the open representative
of $E_j$. In a geodesic plane choose a smooth simple closed curve in
$E_j$ and let $D$ be its closed Jordan disk. In Euclidean orthonormal
affine coordinates $(y,t)$ of the Klein model put this plane at $t=0$.
Choose $a>0$ so small that
$\partial D\times[-2a,2a]\Subset E_j$. Each translated disk lies in
the convex hull of its boundary. Thus $D\times[-2a,2a]\subset C$.
Add the slab $T=D\times[-a,a]$ to the obstacle and call the new
minimizer $E_{j+1}$. It contains $E_j$.

\begin{lemma}\label{lem:slab}
The slab $T$ lies compactly in $(E_{j+1})^\circ_{\rm m}$. The new minimizer
has an embedded $C^{1,1}$ boundary, minimal off $S$, with
$0\le H_{j+1}\le\max_S|H|$ almost everywhere.
\end{lemma}
\begin{proof}
Write $E=E_{j+1}$. The hyperbolic unit field $N=\frac{\nabla t}{|\nabla t|}$
has zero divergence since the level surfaces of $t$ are totally geodesic and it
has constant length. Set $Q=\Int D\times(0,b)$ with $a<b<2a$.
The obstacle fills a neighborhood of the bottom, and $E_j$ contains
a neighborhood of the closed lateral wall. Almost every $b$ is a
level of zero perimeter measure on which both traces agree with the
slice almost everywhere. Gauss--Green on $Q\setminus E$ yields
$$
 \HH^2((D\times\{b\})\setminus E)
 =\int_{Q\cap\partial^*E}\langle N,\nu_E\rangle\dd A .
$$
On the reduced boundary $\partial^*E$ inside $Q$ the normal to
$Q\setminus E$ is $-\nu_E$, and on the missing part of the top it
is $N$. Thus replacing $E$ by $E\cup Q$ changes the perimeter by
$$
 P(E\cup Q)-P(E)=\int_{Q\cap\partial^*E}
 (\langle N,\nu_E\rangle-1)\dd A\le0.
$$
Since $Q\subset C$, the union is admissible. Maximal volume forces $Q\setminus E$ to be null. On
$\Int D\times(-b,0)$ use $-N$ with a regular bottom level. Together
with the wall neighborhoods this covers $T$ by open sets of full
$E$-measure. The earlier slabs stay inside by nesting.

Outside the finitely many closed slabs, all local changes preserving
$\Omega$ preserve the full obstacle. The open complement of the slabs
in $B$ contains the support of perimeter, so Lemma~\ref{lem:common}
applies there with $\lambda=0$. Outward variations and the contact
identity give the curvature bound.
\end{proof}

At stage $j$ let $a_j$ be the supremum of the volume gains from all
admissible slabs, with supremum zero for an empty family. If $a_j=0$,
keep the sequence constant. Otherwise choose a gain at least
$\frac{a_j}{2}$. Since the sets are nested in $C$,
$\sum_j a_j\le2\Vol(C)$ and $a_j\to0$.

\subsection{The increasing limit}

Set $U=\bigcup_j E_j$ and $L=U^\circ_{\rm m}$. A countable cover by
balls shows that $L\setminus U$ is null, and $U\subset L$.
Every ball centered at a boundary point of $L$ meets the open set
$L$ and has positive volume outside $L$ by the definition of
$U^\circ_{\rm m}$. Thus $\partial L=\spt|D\one_L|$. We have
$P(E_j)\le P(C)$ and $\one_{E_j}\to\one_L$ in $L^1$. Using $L$ as
a competitor and then lower semicontinuity gives
$$
 P(E_j)\le P(L)\le\liminf_i P(E_i),\qquad P(E_j)\longrightarrow P(L).
$$
For every $L\subset G\subset B$, passing to the limit in
$P(E_j)\le P(G)$ shows that $L$ is outward minimizing in $B$.

\begin{lemma}\label{lem:compact}
The boundaries $\partial E_j$ converge to $\partial L$ in Hausdorff
distance. Their varifolds converge to the multiplicity-one varifold
of $\partial^*L$. The limit has bounded first variation relative to its
area measure, and $\partial L\setminus S$ is smooth and minimal.
\end{lemma}
\begin{proof}
Let $\mu_j,\mu$ denote the perimeter measures and $\nu_j,\nu$ the
measure-theoretic exterior normals. The convergence in $L^1$ yields
$\nu_j\mu_j\rightharpoonup\nu\mu$ by integration by parts. Any weak
limit of $\mu_j$ dominates $\mu$ by local lower semicontinuity. Since
the supports are contained in $C$ and the masses converge to $\mu(C)$,
this gives $\mu_j\rightharpoonup\mu$. The proof is given in three steps below.

\firststep
For any smooth field $Y$ it follows that
$$
 \lim_j\int|\nu_j-Y|^2\dd\mu_j=\int|\nu-Y|^2\dd\mu .
$$
For a test function $F(x,n)$ Lipschitz in the vector variable, the
error in replacing $\nu_j$ by $Y$ in $\int F(x,\nu_j)\dd\mu_j$
is bounded by
$\operatorname{Lip}_n(F)\mu_j(C)^{\frac{1}{2}}\|\nu_j-Y\|_{L^2(\mu_j)}$.
First let $j\to\infty$ with $Y$ fixed, then approximate $\nu$ in
$L^2(\mu)$ by such fields. Uniform approximation on the unit normal
bundle, using local Lipschitz extensions in the fibers, gives the
claim for continuous tests. Applying this to the plane $n^\perp$
gives the asserted varifold convergence, with limit $\mathcal V$.

\step{2}
Since $\divg_T X$ is continuous in the plane $T$, Lemma~\ref{lem:slab}
gives, for every smooth compactly supported field $X$,
$$
 |\delta_g\mathcal V(X)|=
 \lim_j\left|\int H_j\langle X,\nu_j\rangle\dd\mu_j\right|
 \le\max_S|H|\int |X|\dd\mu ,
$$
and the variation vanishes off $S$. In a conformal chart
$g=e^{2\varphi}g_{\rm e}$ use Euclidean area
$\dd\mu_{\rm e}=e^{-2\varphi}\dd\mu$ with the same tangent planes.
The tangential divergence formula reads
$$
 \delta_g\mathcal V(e^{-2\varphi}X)=\delta_{\rm e}\mathcal V_{\rm e}(X)
 +2\int\langle(\nabla_{\rm e}\varphi)^\perp,X\rangle_{\rm e}\dd\mu_{\rm e}.
$$
The Euclidean generalized mean curvatures of the sequence and limit are
locally uniformly bounded. Monotonicity for integral varifolds
\cite{All,DL} gives a uniform lower mass bound $cs^2$ on small balls
of radius $s$ centered on the supports. Indeed the density bound at
almost every point extends to support points by approximation.
If $x_j\in\partial E_j$ and $x_j\to x$, the mass bound on every
fixed small closed ball about $x$ forces $x\in\spt\mu$. Conversely
every open ball about a point of $\spt\mu$ eventually has positive
$\mu_j$-mass. Compactness of $C$ gives Hausdorff convergence.

In particular each compact subset of $L$ is eventually contained in $E_j$.
Cover it by finitely many balls compactly contained in $L$. They eventually
miss $\partial E_j$, and volume convergence determines their side.

\step{3}
Fix concentric balls $B_r\Subset B_{2r}\Subset\Hyp^3\setminus S$ near
a limit point, with $B_{2r}\Subset B$. The free pieces of $\partial E_j$
in $B_{2r}$ are two-sided stable minimal surfaces. A compactly supported
normal variation can be extended in a tube missing $S$ and the finitely
many closed slabs at that stage. Both signs are admissible.
Truncate at a regular radius between $\frac{3r}{2}$ and $2r$.
The intrinsic distance from $B_r$ to this edge is at least
$\frac{r}{2}$. The interior estimate of Rosenberg, Souam and
Toubiana~\cite{RST} bounds $|\II_j|$ on $B_r$ independently of $j$.

Through each point in a smaller ball one obtains a graphical disk of
uniform radius and bounded slope over the tangent plane. Indeed, lift
radial lines by the tangent projection. The curvature bound keeps the
normal angle small for a uniform intrinsic distance, and no lift reaches
an edge in that distance. Interior estimates for minimal graphs give
smooth subsequential convergence on smaller disks.

At a limit point $x$, choose $x_j\to x$ on the approximating boundaries and take such
a limit disk through $x$. If points outside the chosen local sheets
approach $x$ along a subsequence, take a second disk limit there.
Transverse intersection would persist for the embedded approximants.
In the tangent case restrict both sheets to a common smaller base disk.
They are disjoint, since any intersection would make them the same
sheet by embeddedness and continuation over the disk. After passage
to a subsequence they are ordered. The strong maximum principle forces
the limit disks to agree locally. The limit would then have at least
twice the area measure on an open disk, contrary to multiplicity one.
Thus the support is locally a single smooth minimal graph off $S$.
\end{proof}

\begin{lemma}\label{lem:reg}
The set $L$ has embedded $C^{1,1}$ boundary. Every geodesic plane
transverse to $\partial L$ cuts $\overline L$ in a finite disjoint union
of closed disks, possibly empty.
\end{lemma}

\begin{proof}
By Lemma~\ref{lem:compact} only $\partial L\cap S$ requires a
regularity argument. Again since the proof is long, we divide it into three steps.

\firststep
At $x\in\partial L\cap S$ choose conformal coordinates centered at
$x$ with $\varphi(0)=0$ in which $\Omega$ is locally given by
$z_3<\psi(z')$, where $z'=(z_1,z_2)$ and $\psi(0)=0$, $D\psi(0)=0$.
For $r_i\downarrow0$ the rescaled graphs satisfy
$\frac{|\psi(r_i z')|}{r_i}\le C r_i|z'|^2$ on each compact set for
large $i$. Dilate the Euclidean varifold by $r_i^{-1}$, scaling area
by $r_i^{-2}$. Monotonicity gives a
finite density $\Theta\ge1$. A subsequential varifold limit $\mathcal T$
is stationary since the rescaled mean curvature tends to zero. Its
mass on $B_s(0)$ is $\pi\Theta s^2$, first at radii of zero boundary
mass and then at every radius by continuity from below. In particular
all spheres centered at zero have zero limit mass. Applying monotonicity
on annuli before passing to the limit gives, for $0<a<b$,
$$
 \int_{a<|z|<b}\frac{|\proj_{T^\perp}z|^2}{|z|^4}\dd\mathcal T(z,T)=0,
$$
since the difference of area ratios and the curvature error tend to
zero. Thus $z\in T$ almost everywhere.

Every compact subset of $\{z_3<0\}$ eventually lies inside the
rescaled obstacle and hence inside the rescaled $L$. Thus
$\spt\|\mathcal T\|\subset\{z_3\ge0\}$.
Test stationarity with $\eta(|z|)e_3$, where $\eta$ is a smooth
nonincreasing cutoff constant near zero. We get
$$
 \int\eta'(|z|)\frac{z_3}{|z|}\dd\|\mathcal T\|=0 .
$$
Varying the annulus of decrease puts the support in the horizontal
plane. Testing with a cutoff times $z_3e_3$ shows that the projection
of $e_3$ onto $T$ vanishes almost everywhere. Horizontal test fields
now give zero distributional derivatives of the planar mass measure.
Thus $\mathcal T$ is the horizontal plane with density $\Theta$.

\step{2}
Let $L_i$ denote the rescaling of $L$ and fix $0<\delta<\frac{1}{4}$.
For large $i$ the graph bound gives $B_2\cap\{z_3\le-\delta\}\subset L_i$.
Varifold convergence and the uniform lower mass bound give
$\partial L_i\cap B_2\subset\{|z_3|<\delta\}$.
Choose $1<s_i<1+\delta$ with no perimeter measure on
$\partial B_{s_i}$ and with matching traces there. Compare $L_i$ with
$$
 L_i\cup(B_{s_i}\cap\{z_3<\delta\}).
$$
This is an outward change in $B$ after scaling back. Inside the sphere
the new interface has at most the area of a horizontal disk. On the
sphere the added interface lies in a band of height $2\delta$.
In the rescaled conformal charts the area densities are
$e^{2\varphi(r_i z)}=1+o(1)$ uniformly on $B_2$. The area of the
band $|z_3|\le\delta$ on $\partial B_{s_i}$ is $4\pi s_i\delta$.
Cancel the unchanged perimeter outside $B_{s_i}$ and use
$B_1\subset B_{s_i}$. Outward minimality gives
$$
 \pi\Theta=\lim_iP_{\rm e}(L_i;B_1)
 \le\pi(1+\delta)^2+4\pi(1+\delta)\delta .
$$
Letting $\delta$ decrease to zero yields $\Theta=1$. The area ratio
tends to one, the tilt excess relative to the horizontal plane tends
to zero, and the rescaled mean curvature bound tends to zero.
Allard's regularity theorem~\cite{All,DL} gives a single $C^{1,\alpha}$
graph on a smaller ball. Each side has almost everywhere constant
indicator, and the constants must differ since $x$ is in the perimeter
support. With our open representative this is the boundary of a
subgraph. By Lemma~\ref{lem:compact} this graph is minimal off $S$
and satisfies the first variation bound in Lemma~\ref{lem:common}(ii)
with $C_{U'}=\max_S|H|$. Applying that lemma with $O=\Omega$ and
$\lambda=0$ gives $C^{1,1}$ regularity.

\step{3}
A transverse section is compact with boundary a finite union of
$C^{1,1}$ Jordan curves. If a component has a hole, one can take a
smooth Jordan curve in its interior enclosing a point outside
$\overline L$, by moving slightly into the component from the inner
boundary. Choose a fixed slab with its extended lateral wall compactly
contained in $L$ and with an open ball in its interior disjoint from
$\overline L$. By Lemma~\ref{lem:compact} the entire extended wall lies
in $E_j$ for all large $j$. Adding this slab gains at least the volume
of the ball, contradicting $a_j\to0$. The planar Jordan theorem gives
the disk assertion.
\end{proof}

\section{Plane sections and the convex hull}\label{sec:planes}

The Euclidean section formula of Topping~\cite[Lemma 2.1]{Top}, in
the normalization of Fogagnolo and Mazzieri~\cite[Proposition 5.1]{FM},
expresses total mean curvature as an integral of Euler characteristics.
In $\Hyp^3$ the curvature of the planes contributes a volume term.

We now use the hyperboloid $\langle X,X\rangle=-1$, $X_0>0$, in $\R^{3,1}$
with $\langle X,Y\rangle=-X_0Y_0+X'\cdot Y'$. Parametrize the space
$\PP$ of oriented geodesic planes by spacelike unit vectors,
$$
 P_n=\{X:\langle X,n\rangle=0\},\qquad
 n=(\sinh t,\cosh t\,\omega),\qquad
 \dd P=\cosh^2t\dd t\dd\sigma(\omega),
$$
where $t\in\R$, $\omega\in\Sp^2$ and $\dd\sigma$ denotes standard area.
The measure $\dd P$ is the absolute volume element of the induced
Lorentz metric. Both orientations are counted.

\begin{lemma}\label{lem:crofton}
Let $E\subset\Hyp^3$ be a relatively compact open set with $C^{1,1}$
boundary. With the integrand on the left defined to be zero on planes
nontransverse to $\partial E$, we have
$$
 \int_{\PP}\chi(\overline E\cap P)\dd P
 =\int_{\partial E}H_E\dd A-2\Vol(E).
$$
\end{lemma}
\begin{proof}
On the incidence set $\langle X,n\rangle=0$, disintegration in the two
orders gives
$$
 \dd P\dd A_P=\dd V(X)\dd\sigma_X(n),\qquad
 \dd P\dd l=\sin\theta\dd A(X)\dd\sigma_X(n).
$$
Here $\dd\sigma_X$ is area on the unit sphere in $T_X\Hyp^3$, and
the second identity is restricted to $X\in\partial E$, with intersection
arclength $\dd l$ and angle $\theta$ between $n$ and $\nu_E$. Indeed,
at a zero the gradient of the incidence function in $X$ is $n$ and
its tangential projection onto $\partial E$ has length $\sin\theta$.
To compute the fiber measure with $X$ fixed, move $X$ to $(1,0,0,0)$.
The function becomes $-\sinh t$, with derivative of absolute value one
at zero. Thus the conditional density in $n$ is $\dd\sigma_X$. In the
other order the coarea factor at $X$ is one in the ambient space and
$\sin\theta$ on the boundary. More explicitly, the density on the
regular incidence manifold obtained by disintegrating
$\dd P\dd A(X)$ at zero is $\frac{\dd P\dd l}{\sin\theta}$ in plane coordinates
and $\dd A(X)\dd\sigma_X(n)$ in point coordinates. The exceptional
directions $n=\pm\nu_E(X)$ have zero fiber measure.

The nontransverse planes lie in the two Lipschitz images
$X\mapsto\pm\nu_E(X)$ and have measure zero. On a transverse section
write $T$ for a unit tangent to its boundary. The outer conormal
in the plane is $\frac{\nu_E-\cos\theta\,n}{\sin\theta}$. Since the
plane is totally geodesic, the geodesic curvature in Gauss--Bonnet
is $\frac{\II(T,T)}{\sin\theta}$. The incidence formula discards the
null set of failure of twice differentiability on almost every curve.
It also cancels the denominator, giving absolute integrability bounded
by $4\pi\int_{\partial E}|\II|\dd A$. For fixed $X$, rotation around
$\nu_E$ distributes the tangent line uniformly, so
$\int_{\Sp_X^2}\II(T,T)\dd\sigma_X=2\pi H_E$. The sectional curvature
is $-1$ and the integral of section areas is $4\pi\Vol(E)$. Integrate
the identity
$$
 2\pi\chi(\overline E\cap P)
 =-\HH^2(E\cap P)+\int_{\partial E\cap P}\frac{\II(T,T)}{\sin\theta}\dd l
$$
and divide by $2\pi$. This form of Gauss--Bonnet follows by
approximating the finitely many regular boundary curves in $C^1$ and
$W^{2,2}$ in arclength charts. The approximants remain embedded and
isotopic to the original curves and their integrated curvatures converge.
\end{proof}

We set $V_C=\Vol(C)$ and define
$$
 M_C=2V_C+\int_{\PP}\one_{\{P\cap C\ne\varnothing\}}\dd P .
$$
For a smooth convex body this equals its integrated mean curvature.
Every plane meeting $C$ meets $\overline\Omega$ since a linear functional
in the Klein model takes the same interval of values on the connected
set $\overline\Omega$ as on its convex hull. Since
$\overline\Omega\subset\overline L$, Lemma~\ref{lem:reg} gives Euler
characteristic at least one for almost every such section of $\overline L$.
Also $\partial L\cap S\subset S^*\cap S$ by nesting. Only contacts
contribute to the mean curvature integrals, and $H^*\ge0$ there.
Since $\Vol(L)\ge V^*$, Lemma~\ref{lem:crofton} yields
\begin{equation}\label{eq:bridge}
 M^*-2V^*\ge\int_{\partial L}H_L\dd A-2\Vol(L)\ge M_C-2V_C .
\end{equation}

\section{Two estimates for hyperbolic convex bodies}\label{sec:convex}

For a smooth geodesically convex body $K$ write $A_K,V_K,M_K$ for
its area, volume and integrated mean curvature.

\subsection{The support function and the Onofri inequality}

The future null vector $X+\nu$ at $X\in\partial K$ determines $z\in\Sp^2$
and $h$ by $X+\nu=e^h(1,z)$. Differentiation and the Lorentz inner
product give, with $B_K(v)=\nabla_v\nu$ and $\sigma$ the round metric,
$$
 e^{2h}z^*\sigma=g_{\partial K}\big((I+B_K)\,\cdot,(I+B_K)\,\cdot\big).
$$
By convexity $I+B_K$ is positive definite. Thus $z$ is a local
diffeomorphism and hence a diffeomorphism, since $\partial K$ is
compact and connected and $\Sp^2$ is simply connected. We use $z$ as
parameter. The Gauss equation $K_{\rm int}=\kappa_1\kappa_2-1$ and
Gauss--Bonnet give
\begin{equation}\label{eq:mass}
 \int_{\Sp^2}e^{2h}\dd\sigma
 =\int_{\partial K}(1+\kappa_1)(1+\kappa_2)\dd A=4\pi+2A_K+M_K .
\end{equation}

\begin{proposition}\label{prop:energy}
For the horospherical support function $h$ of $K$, we have
\begin{align}
 M_K-4V_K&=\int_{\Sp^2}(|\nabla_\sigma h|^2+2h)\dd\sigma
 \label{eq:energy}\\
 &\ge4\pi\log\left(1+\frac{2A_K+M_K}{4\pi}\right).
 \label{eq:convex}
\end{align}
Equality in \eqref{eq:convex} holds precisely for geodesic balls.
\end{proposition}

\begin{proof}
Let $T=I+B_K$. By Codazzi, $(\nabla_v T)w=(\nabla_w T)v$, so
$\widetilde\nabla_v w=T^{-1}\nabla^{\partial K}_v(Tw)$ is torsion free
and compatible with $g_{\partial K}(T\,\cdot,T\,\cdot)$. Its curvature
operator is $T^{-1}\operatorname{Rm}^{\partial K}(v,w)T$. In a principal
frame the Gauss curvature is $\frac{K_{\rm int}}{\det T}$ and the area form is
$\det T\dd A$. The conformal curvature formula now gives
$$
 K_{\rm int}\dd A=(1-\Delta_\sigma h)\dd\sigma .
$$
Along a smooth convex family $K_s$ we may keep $z$ fixed.
Differentiating $\langle X,(1,z)\rangle=-e^{-h}$ gives
$$
 e^{-h}\partial_s h=\langle\partial_s X,(1,z)\rangle
 =e^{-h}\langle\partial_s X,X+\nu\rangle=e^{-h} f,
$$
where $f$ is the outward normal speed. The normal
parts of the variations of $H$ and area are
$-\Delta_{\partial K_s} f-(|\II|^2-2)f$ and $Hf\dd A$.
Tangential terms integrate out on a closed surface. Thus
\begin{align*}
 \frac{\mathrm d}{\mathrm ds}(M_{K_s}-4V_{K_s})
 &=\int_{\partial K_s}(H^2-|\II|^2-2)f\dd A
 =2\int_{\partial K_s}K_{\rm int}f\dd A\\
 &=\frac{\mathrm d}{\mathrm ds}\int_{\Sp^2}(|\nabla_\sigma h|^2+2h)\dd\sigma .
\end{align*}
To determine the constant, dilate the Klein image $y=\frac{X'}{X_0}$
by $y\mapsto sy$, $0<s\le1$. The bodies stay smooth and convex and the
inverse parametrizations depend smoothly on $s>0$. The pulled-back
metric times $s^{-2}$ is
$$
 \frac{|\mathrm dy|^2}{1-s^2|y|^2}
 +\frac{s^2(y\cdot\mathrm dy)^2}{(1-s^2|y|^2)^2}.
$$
This metric converges smoothly on the fixed body. Its boundary curvatures
and area stay bounded. Restoring the length scale $s$ gives
$M_{K_s}=O(s)$ and $V_{K_s}=O(s^3)$. Also $X'=O(s)$ and
$X_0=1+O(s^2)$. Differentiating in $z$ and using
$\langle\mathrm dX,(1,z)\rangle=0$, we obtain
$$
 e^{-h}=X_0-X'\cdot z,\qquad
 e^{-h}\nabla_\sigma h=\proj_{T_z\Sp^2}X' .
$$
Both $h$ and its gradient are $O(s)$. The constant is zero, proving
\eqref{eq:energy}.

By Onofri's inequality~\cite{Ono} and \eqref{eq:energy},
$$
 M_K-4V_K\ge4\pi\log\left(\frac{1}{4\pi}\int_{\Sp^2}e^{2h}\dd\sigma\right).
$$
Equation~\eqref{eq:mass} now gives \eqref{eq:convex}.
Let $\rho=\frac{1}{2}\log(1+\frac{2A_K+M_K}{4\pi})>0$.
In the equality case $e^{2(h-\rho)}\sigma$ is a M\"obius pullback of
$\sigma$. The length factor of such a map is
$\frac{1}{p_0-p'\cdot z}$ for some $p=(p_0,p')\in\Hyp^3$.
Indeed, for the Lorentz isometry $\Lambda$ inducing the map
$\psi$ on the projectivized future light cone, write
$\Lambda(1,z)=\alpha(z)(1,\psi(z))$ and $p=\Lambda^{-1}(1,0,0,0)$. Taking inner products of
differentials gives $\sigma=\alpha^2\psi^*\sigma$, with
$\alpha=-\langle p,(1,z)\rangle$.
An orientation reversal can be absorbed by a reflection.
Thus $-\langle p,X+\nu\rangle=e^\rho$. Move $p$ to the hyperbolic
origin. In the new parametrization $h=\rho$, so $X'$ is parallel to
$z$ by the projection identity. The equations $X_0-X'\cdot z=e^{-\rho}$
and $\langle X,X\rangle=-1$ give $X=(\cosh\rho,\sinh\rho\,z)$.
The ball formulas in the introduction give the converse.
\end{proof}

\subsection{The circumradius}

Let $R>0$ be the radius of the smallest ball containing
$\overline\Omega$. It is also the circumradius of $C$ by convexity of
geodesic balls. To estimate \eqref{eq:energy} from below we first
minimize the energy along a meridian subject to the support of one
contact point of that ball. Set
$$
 b_R(x)=-\log(\cosh R-x\sinh R),\qquad
 I_a(u)=\int_a^1\big((1-x^2)u'^2+2u\big)\dd x .
$$

\begin{lemma}\label{lem:ode}
Let $0\le a<1$ and $u\in C([a,1])\cap C^1([a,1))$. If $I_a(u)$
is finite and $u\ge b_R$, then $I_a(u)\ge R(1-a^2)$.
\end{lemma}
\begin{proof}
The function $w(x)=\partial_R b_R(x)=
\frac{x\cosh R-\sinh R}{\cosh R-x\sinh R}$ satisfies
$w'=e^{2b_R}$ and $(1-x^2)b_R'=x-w$. Take
$$
 x_0=\frac{\sinh R+a\cosh R}{\cosh R+a\sinh R}\in(a,1),
 \qquad w(x_0)=a .
$$
Set $v=b_R$ on $[x_0,1]$ and extend continuously to the left by
$(1-x^2)v'=x-a$. The derivatives match at $x_0$ and on the left
$(v-b_R)'=\frac{w-a}{1-x^2}\le0$, so $v\ge b_R$. The flux
$(1-x^2)v'$ is continuous, has derivative one on the left and
$1-e^{2b_R}$ on the right, and vanishes at the two endpoints.
Expanding the square and integrating by parts gives
$$
 I_a(u)-I_a(v)=\int_a^1(1-x^2)(u'-v')^2\dd x
 +2\int_{x_0}^1 e^{2b_R}(u-v)\dd x\ge0 .
$$
At the right endpoint one may truncate at $1-\eps$ and use boundedness of $u-v$
and the vanishing flux. To compute the minimum, note that on the left
$$
 v(x)=b_R(x_0)-\int_x^{x_0}\frac{\tau-a}{1-\tau^2}\dd\tau .
$$
Thus $\partial_R v=w(x_0)$ there, since the terms containing
$\partial_R x_0$ cancel. On the right $\partial_R v=w(x)$. The moving
endpoint terms in $\partial_R I_a(v)$ also cancel by $C^1$ matching.
Integration by parts gives
$$
 \frac{\mathrm d}{\mathrm dR}I_a(v)
 =2\int_{x_0}^1e^{2b_R}w\dd x=2\int_a^1 w\dd w=1-a^2 .
$$
As $R\downarrow0$, $x_0\to a$ and $v,v'$ tend uniformly to zero.
Integration in $R$ proves the assertion.
\end{proof}

\begin{lemma}\label{lem:radius}
If $K\supset C$ is smooth and geodesically convex, then $M_K-4V_K\ge4\pi R$.
\end{lemma}
\begin{proof}
Put the circumcenter at the origin. Use \eqref{eq:balance} for $C$,
so that $y_i=(\cosh R,\sinh R\,e_i)\in K$. At $X\in\partial K$ the
supporting half-space gives $\langle y_i,\nu\rangle\le0$, while
$-\langle y_i,X\rangle\ge1$. Consequently
$$
 1\le-\langle y_i,X+\nu\rangle
 =e^{h(z)}(\cosh R-\sinh R\,z\cdot e_i),\qquad h(z)\ge b_R(z\cdot e_i).
$$
Partition $\Sp^2$ according to the maximizing index in
$F(z)=\max_i z\cdot e_i$. The ties have measure zero, and $F\ge0$
by \eqref{eq:balance}. On the $i$th cell write
$z=xe_i+\sqrt{1-x^2}\,\eta$ with $\eta\perp e_i$ a unit vector of
azimuth $\phi$. For $x<1$ the cell conditions are $x\ge0$ and
$$
 \frac{x}{\sqrt{1-x^2}}\ge
 \frac{\eta\cdot e_j}{1-e_i\cdot e_j}\qquad(j\ne i).
$$
Each meridian therefore cuts out an interval $a(\phi)\le x\le1$.
The area element is $\dd x\dd\phi$ and
$(1-x^2)h_x^2\le|\nabla_\sigma h|^2$, so the weighted energy stays
finite up to the pole. Apply Lemma~\ref{lem:ode} on each interval,
use $1-a^2=2\int_a^1x\dd x$ and sum in \eqref{eq:energy} to get
$$
 M_K-4V_K\ge2R\int_{\Sp^2}F(z)\dd\sigma .
$$
For the Euclidean mean width estimate underlying the next step,
see also Fogagnolo and Mazzieri~\cite[Section 6]{FM}.
Write $\beta(z)=\sum_i\omega_i|z\cdot e_i|$ and let $s$ be the total
weight of the positive projections. Outside the finitely many great
circles $z\cdot e_i=0$, the balance condition forces projections of
both signs, so $0<s<1$.
The positive and negative projections have weighted absolute sums
$\frac{\beta}{2}$ each. Hence
$$
 F(z)+F(-z)\ge\frac{\beta(z)}{2}
 \left(\frac{1}{s}+\frac{1}{1-s}\right)\ge2\beta(z).
$$
Each $|z\cdot e_i|$ has integral $2\pi$. Thus $\int_{\Sp^2}F\dd\sigma
\ge2\pi$, as required.
\end{proof}

\section{Proof of Theorem~\ref{th:hyp}}\label{sec:htransfer}
 In this section, we prove Theorem~\ref{th:hyp} in four steps.
 
\begin{proof}[Proof of Theorem~\ref{th:hyp}]
Suppose first that $\Omega$ is connected.

\firststep
Write $C'$ for the Klein image of $C$. Convolve the squared Euclidean
distance to $C'$ with a smooth nonnegative probability kernel supported
in the ball of radius $\eps$, and add $\eps^2|y|^2$. The resulting
smooth strictly convex function is at most $2\eps^2$ on $C'$.
At distance $d$ from $C'$ it is at least $(d-\eps)_+^2$.
For small $\eps$ its sublevel at $\eps$ therefore contains $C'$,
lies within $\eps+\sqrt\eps$ of $C'$, and has smooth boundary
since the only critical value is less than $\eps$. Inverting the projection gives smooth
convex bodies $C\subset K_\eps\Subset B$ with $V_{K_\eps}\to V_C$.

A plane disjoint from $C$ has positive distance from $C$, and one
meeting $C$ meets every $K_\eps$. The planes meeting $B$ have finite
measure. Lemma~\ref{lem:crofton} and dominated convergence imply
$M_{K_\eps}\to M_C$. Each $K_\eps$ is admissible for $E_0$, so
$A_{K_\eps}\ge A^*$. Decrease the area to $A^*$ in \eqref{eq:convex}
and pass to the limit there and in Lemma~\ref{lem:radius}. This gives
$$
 M_C-4V_C\ge4\pi\max\left\{R,\log\left(1+\frac{2A^*+M_C}{4\pi}\right)\right\}.
$$
By \eqref{eq:bridge}, $M^*+2(V_C-V^*)\ge M_C$. The function
$x\mapsto x-4\pi\log(1+\frac{2A^*+x}{4\pi})$ is increasing on $[0,\infty)$.
Thus we can replace $M_C$ on both sides by $M^*+2(V_C-V^*)$ and then
decrease its value inside the logarithm to $M^*$. Rearranging gives
\begin{equation}\label{eq:hhull}
 M^*-4V^*\ge2(V_C-V^*)+4\pi\max\{R,\log Q^*\},\qquad
 Q^*=1+\frac{2A^*+M^*}{4\pi}.
\end{equation}

\step{2}
Set $\Delta A=A-A^*$, $\Delta V=V^*-V$ and $\Delta M=M-M^*$.
Write $\Sigma_1=S\setminus S^*$ and $\Sigma_2=S^*\setminus S$.
Minimality and inclusion give $\Delta A,\Delta V\ge0$. Since $H^*=0$
on $\Sigma_2$ and $H=H^*\ge0$ almost everywhere on the common part,
$\Delta M=\int_{\Sigma_1}|H|\dd A\ge0$. Let $s$ be distance from the
circumcenter and $B_t=\{s<t\}$. Since $\nabla^2\cosh s=(\cosh s)g$,
subtracting the first variations of the two surfaces along
$\nabla\cosh s$ yields
$$
 2\int_{\Sigma_1}\cosh s\dd A-2\int_{\Sigma_2}\cosh s\dd A
 =\int_{\Sigma_1}H\langle\nabla\cosh s,\nu\rangle\dd A
 \le\sinh R\,\Delta M .
$$
For almost every $0<t<R$, the two traces of each set on $\partial B_t$
agree and neither perimeter measure charges that sphere. Gluing
$E_0$ inside to $\Omega$ outside gives the competitor
$\Omega\cup(E_0\cap B_t)$, so
$$
 P(E_0)\le P(E_0;B_t)+P(\Omega;\Hyp^3\setminus\overline B_t)
 +\HH^2((E_0\setminus\Omega)\cap\partial B_t).
$$
After cancelling the part inside $B_t$ and the common part outside,
this reads
$$
 |\Sigma_2\setminus B_t|-|\Sigma_1\setminus B_t|
 \le\HH^2((E_0\setminus\Omega)\cap\partial B_t).
$$
Multiply by $2\sinh t$ and integrate. The left hand side becomes
$2(\int_{\Sigma_2}-\int_{\Sigma_1})(\cosh s-1)\dd A$, and coarea
gives $2\int_{E_0\setminus\Omega}\sinh s\dd V$ on the right. Adding
to the first variation estimate gives
\begin{equation}\label{eq:loss}
 2\Delta A\le\sinh R\,(\Delta M+2\Delta V).
\end{equation}

\step{3}
Put $Q=1+\frac{2A+M}{4\pi}$ and
$y=\frac{\Delta M+4\Delta V}{4\pi}\ge0$.
By \eqref{eq:loss} and $1+\sinh R\le e^R$,
$$
 Q=Q^*+\frac{2\Delta A+\Delta M}{4\pi}
 \le Q^*+(1+\sinh R)y\le\max\{Q^*,e^R\}(1+y).
$$
Use \eqref{eq:hhull} and $M-4V=M^*-4V^*+4\pi y$ to obtain
$$
 M-4V-4\pi\log Q\ge2(V_C-V^*)+4\pi\big(y-\log(1+y)\big)\ge0.
$$
Equality forces $V_C=V^*$ and $y=0$, hence $V_C=V$. A point of
$\Int C$ outside $\overline\Omega$ would give a missing ball of positive
volume. Since $C=\overline{\Int C}$, we have $\overline\Omega=C$, and
$\partial\Omega=\partial\overline\Omega$ implies $\Omega=\Int C$.
The original boundary is smooth, so Proposition~\ref{prop:energy}
characterizes equality. Conversely every ball attains equality.

\step{4}
The compact smooth manifold $\overline\Omega$ has finitely many
components, each with connected interior, and their closures are disjoint.
For the whole set keep $Q=1+\frac{2A+M}{4\pi}$.
For $N\ge2$ components let $q_i=\frac{2A_i+M_i}{4\pi}>0$, where
$A_i,M_i$ are their boundary integrals. Additivity gives
$$
 M-4V\ge4\pi\log\prod_{i=1}^N(1+q_i)
 >4\pi\log\left(1+\sum_{i=1}^Nq_i\right)=4\pi\log Q .
$$
Thus equality requires exactly one component.
\end{proof}

\section{Polarization: Perimeter and volume on the three-sphere}\label{sec:hull}

In the remainder of the paper, we study the spherical case.
We work on the whole sphere. To compare perimeter at fixed volume
and, later, at fixed slice areas, we use the same family of reflections.

 We now introduce the polarization process.
For a unit vector $n\in\R^4$ let $R_nx=x-2(x\cdot n)n$. In $x\cdot n>0$
we replace a function $v(x)$ by the larger of $v(x)$ and $v(R_nx)$, and
use the smaller value on the other side. Applied to $\one_E$ this defines
$E^n$, with
$$
 \Vol(E^n)=\Vol(E),\qquad P(E^n)\le P(E).
$$
For smooth functions the two sides agree on the mirror. Pairing points
and using locality of weak derivatives where the two values agree
preserves the integral of the gradient norm. Smooth approximation of
$\one_E$ by convolution on the rotation group converges in $L^1$ with
total variation at most $P(E)$ by convexity and isometry invariance.
Sorting two numbers is nonexpansive for their $\ell^1$ distance,
so the polarized approximants converge in $L^1$ to $\one_{E^n}$.
Lower semicontinuity gives the perimeter inequality.

Fix a unit vector $e_0$ and write $x_0=x\cdot e_0$. In a class preserved
by a given polarization with $n\cdot e_0>0$, suppose $E$ maximizes
$\int_E x_0\dd V$. The increase under polarization is
$$
 2(n\cdot e_0)\int_{\{x\cdot n>0\}}(x\cdot n)
 \big(\one_E(R_nx)-\one_E(x)\big)_+\dd V .
$$
Thus $\one_E(x)\ge\one_E(R_nx)$ almost everywhere on $x\cdot n>0$.
Fix $x$ there and integrate over small balls about $x$. If $R_nx$
has density one, so does $x$. This proves the pointwise ordering of
the density-one representative for each allowed reflection, without
intersecting a family of full-measure sets. In particular, to compare
$x_0>y_0$ we may use $n=\frac{x-y}{|x-y|}$ whenever this polarization
is allowed.

To prove isoperimetry it suffices to consider a set of finite perimeter
and volume strictly between zero and $2\pi^2$. Among sets of the same
volume and no larger perimeter, choose a maximizer of the moment by
$BV$ compactness and lower semicontinuity of perimeter. For this
maximizer the ordering holds for every pair with $x_0>y_0$. Thus it
agrees with a ball about $e_0$ up to one latitude of zero volume,
proving the spherical isoperimetric inequality.

A ball of radius $\rho$ has
perimeter $4\pi\sin^2\rho$ and volume $2\pi\rho-\pi\sin(2\rho)$.
The isoperimetric profile has derivative $2\cot\rho$ with respect to
volume and is concave. Comparing with the chord from zero to half
the volume of $\Sp^3$ gives
\begin{equation}\label{eq:cheeger}
 P(E)\ge\frac{4}{\pi}\Vol(E)\qquad\text{if }\Vol(E)\le\pi^2 .
\end{equation}

\begin{lemma}\label{lem:hull}
Let $O$ be a nonempty connected union of open balls of a common radius
$\eps\in(0,\frac{\pi}{2})$ in $\Sp^3$. Suppose $O$ admits a superset
of volume at most $\pi^2$ and perimeter less than $4\pi$.
For $0\le\lambda<\frac{4}{\pi}$ the problem
\begin{equation}\label{eq:hull}
 \min\big\{P(E)+\lambda\Vol(E): E\supset O,\ \Vol(E)\le\pi^2\big\}
\end{equation}
has a solution. Each solution has volume less than $\pi^2$ and admits
an open representative containing $O$ with connected embedded $C^{1,1}$
boundary. Its exterior is connected. The free boundary off $\overline O$
is smooth with $H_E=-\lambda$.
\end{lemma}
\begin{proof}
Containment of $O$ and the volume constraint are closed in $L^1$.
Compactness and lower semicontinuity give a minimizer. Its energy
is at most that of the given superset. Volume $\pi^2$ would require
perimeter at least $4\pi$ by isoperimetry. Thus
\begin{equation}\label{eq:slack}
 P(E)+\lambda\Vol(E)<4\pi+\lambda\pi^2,\qquad\Vol(E)<\pi^2 .
\end{equation}
In balls of volume less than $\pi^2-\Vol(E)$, local changes preserving
the obstacle are allowed. Lemma~\ref{lem:common} supplies the regularity.

A finite cover by one-sided boundary charts shows that there are finitely many
components on each side, and the perimeters of the exterior components
sum to $P(E)$. Only one interior component can meet the connected set
$O$. Removing another would strictly lower the energy, so $E$ is
connected. If every exterior component has volume at most $\pi^2$,
summing \eqref{eq:cheeger} gives
$$
 P(E)+\lambda\Vol(E)\ge4\pi+\lambda\pi^2+
 \left(\frac{4}{\pi}-\lambda\right)(\pi^2-\Vol(E)),
$$
contrary to \eqref{eq:slack}. Thus one exterior component has volume
greater than $\pi^2$. Filling all the others leaves volume less than
$\pi^2$ and, if any were present, strictly lowers the functional by
\eqref{eq:cheeger}. Both sides are therefore connected. Each boundary
component separates $\Sp^3$ by Jordan--Brouwer. The interior and exterior
lie on opposite sides of it, which precludes a second boundary component.
\end{proof}

\section{A family of parallel neighborhoods and the critical radius}\label{sec:parallel}

Let $E\subset\Sp^3$ be open with compact embedded $C^{1,1}$ boundary,
and suppose that $E$ lies locally on one side of its boundary.
For the parallel sets write $E_0=E$.
For $h>0$ put $E_h=\{x:\dist(x,E)<h\}$ and for $h<0$ put
$E_h=\{x:\dist(x,E^c)>-h\}$. When $|h|$ is small, $p(h)=P(E_h)$
satisfies
\begin{align}
& p(h)=p(0)\cos^2 h+\sin h\cos h\int_{\partial E}H_E\dd A
 +(2\pi\chi(\partial E)-p(0))\sin^2 h,\label{eq:tube}\\
& p''(h)+4p(h)=4\pi\chi(\partial E),\qquad
 \frac{\mathrm d}{\mathrm dh}\Vol(E_h)=p(h).\label{eq:tubeode}
\end{align}

To justify the formulas, use compactness and the quadratic
remainder in boundary charts to obtain $|\nu_E(x)\cdot(x-z)|\le C|x-z|^2$
on $\partial E$. Thus
$$
 (\cos h\,x+\sin h\,\nu_E(x))\cdot(x-z)
 \ge\left(\frac{\cos h}{2}-C|\sin h|\right)|x-z|^2 .
$$
For small $|h|$ the normal image has $x$ as its unique closest point.
Conversely a nearest geodesic to the boundary is normal, so the map
gives a two-sided tube. The nearest point is continuous by compactness.
Off the surface in the tube, differentiate
$\max_{z\in\partial E}x\cdot z$ by bounding differences using the old
and new maximizers. This gives $C^1$ signed distance there with unit
gradient. The level sets are the corresponding parallel boundaries.
The Lipschitz normal map at distance $h$ has tangential differential
$\cos h\,I+\sin h\,\nabla\nu_E$ almost everywhere and is injective.
Its area Jacobian is
$(\cos h+\kappa_1\sin h)(\cos h+\kappa_2\sin h)$, with both factors
positive for $|h|$ small in terms of $\|\II\|_\infty$.
Coarea gives $\Vol(E_h)-\Vol(E)=\int_0^h p(s)\dd s$, also for negative
$h$. The area formula gives \eqref{eq:tube} upon using
$$
 \int_{\partial E}(1+\kappa_1\kappa_2)\dd A=2\pi\chi(\partial E).
$$
For this identity, flow by a smooth transverse field to obtain a
$C^{1,1}$ collar. Approximate its time coordinate in $C^1$ by smooth
functions. A sufficiently close smooth zero level meets each short flow
line once. Over this reference surface approximate the original flow
height smoothly in $C^1\cap W^{2,2}$. The topology is fixed, the metrics
converge uniformly, and the second fundamental forms converge in $L^2$.
The determinants in the Gauss equation converge in $L^1$, giving the
identity by the smooth Gauss--Bonnet formula.


Until Section~\ref{sec:conclusion} we suppose that $S$ is connected
and $0<A<4\pi$. We now introduce the critical radius.
By separation, $\Omega$ is the relatively compact side of $S$ in the
hemisphere and is connected. Put $O_0=\Omega$ and
$O_t=\{x:\dist(x,\Omega)<t\}$ for $t>0$. Define
\begin{equation}\label{eq:time}
 T=\sup\{t\ge0:\ \exists E\supset O_t,\ \Vol(E)\le\pi^2,\ P(E)<4\pi\},
 \qquad r=\frac{\pi}{2}-T .
\end{equation}
Small outer parallels of $\Omega$ show $T>0$ as $\Vol(\Omega)<\pi^2$.
If $B_\eps(y)\subset\Omega$, then $O_t$ contains
$B_{t+\eps}(y)$ for $t+\eps<\pi$. Hence $T\le\frac{\pi}{2}-\eps$.
The admissible times form an initial interval by inclusion. Each $O_t$ for
$0<t\le T$ is a connected union of balls of radius $t$, and $O_0$
is a union of balls of a fixed small radius.

If $T$ were admissible, Lemma~\ref{lem:hull} at $O_T$ with $\lambda=0$
would give a minimizer of volume less than $\pi^2$ and perimeter below
$4\pi$. By \eqref{eq:tube} its small outer parallel would satisfy
both bounds and contain $O_{T+h}$, since $(O_T)_h=O_{T+h}$ for
$h>0$ by subdivision of minimizing geodesics.
This contradicts the definition of $T$.

\begin{proposition}\label{prop:pressure}
Let $\delta=\frac{7}{16}$. For $0\le t<T$ we set
\begin{equation}\label{eq:lambda}
 D=T-t,\qquad K=\sin D\cos D,\qquad Q=\delta+\sin^2D,\qquad
 \lambda(t)=\frac{2K}{Q}.
\end{equation}
Every minimizer $E$ of \eqref{eq:hull} for $O_0,\lambda(0)$ satisfies
\begin{equation}\label{eq:tangent}
 \int_{\partial E}H_E\dd A\ge4\pi\tan r+2\cot(2r)P(E).
\end{equation}
\end{proposition}

\begin{proof}
Write $F(t)$ for the minimum in \eqref{eq:hull} with $O_t,\lambda(t)$.
The arithmetic-geometric mean inequality gives
$$
 0<\lambda(t)=\frac{2\tan D}{\delta+(1+\delta)\tan^2 D}
 \le\frac{1}{\sqrt{\delta(1+\delta)}}=\frac{16}{\sqrt{161}}<\frac{4}{\pi}.
$$
This ensures the volume constraint is inactive by Lemma~\ref{lem:hull}.
We explain the choice of $\delta$ in Section~\ref{sec:conclusion}.

\firststep
Let $E$ be any minimizer at a fixed time $t$.
For sufficiently small $|h|$ with $0<t+h<T$, $\Vol(E_h)<\pi^2$
and $E_h\supset O_{t+h}$. For positive $h$ split a minimizing geodesic.
For $-t<h<0$ and $x\in O_{t+h}$ use
$\dist(x,E^c)\ge t-\dist(x,\Omega)>-h$. Thus
\begin{equation}\label{eq:support}
 F(t+h)\le p(h)+\lambda(t+h)\Vol(E_h)
\end{equation}
with equality at $h=0$. In particular $F$ is upper semicontinuous.

For $0\le t<T$ take any sequence $t_j\in[0,T)$ tending to $t$ and
pass to a subsequence realizing the lower limit of $F(t_j)$.
For $t=T$ take $t_j\uparrow T$ such that
$F(t_j)\to\liminf_{s\uparrow T}F(s)$. In either case choose minimizers
$E_j$ at $t_j$. By \eqref{eq:slack} they have bounded perimeter, so
a subsequence converges in $L^1$ to a set $G$ of volume at most $\pi^2$.
For $t>0$ the sets $E_j$ eventually contain each $O_s$, $0<s<t$.
Taking a countable sequence $s\uparrow t$ gives $G\supset O_t$.
At $t=0$ all $E_j$ contain $\Omega$.

For $t<T$ lower semicontinuity of perimeter gives
$F(t)\le P(G)+\lambda(t)\Vol(G)\le\lim_j F(t_j)$, proving continuity
on $[0,T)$. At $t=T$ we have $P(G)\ge4\pi$ since $T$ is inadmissible.
Using \eqref{eq:slack} and $\lambda(s)\to0$ as $s\uparrow T$, we obtain
$$
 4\pi\le P(G)\le\liminf_{s\uparrow T} F(s)
 \le\limsup_{s\uparrow T} F(s)
 \le\lim_{s\uparrow T}(4\pi+\lambda(s)\pi^2)=4\pi .
$$

\step{2}
For $\tau=t+h$ evaluate $D,K,Q$ at $\tau$. Since
$D'=-1$ and $K'=-\cos(2D)$, \eqref{eq:tubeode} gives
$$
 \frac{\mathrm d}{\mathrm d\tau}
 \big(\cos(2D)p(h)+Kp'(h)-4\pi\cos^2D\big)
 =4\pi K\big(\chi(\partial E)-2\big).
$$
To realize this nonincreasing quantity as a slope, multiply
\eqref{eq:support} by $\frac{Q}{K}$ to make the volume coefficient
constant and set
$$
 \xi(t)=\delta\cot D-(1+\delta)\tan D,\qquad
 y(\xi(t))=\frac{Q}{K}F(t)-4\pi(t+\delta\cot D).
$$
Then $\xi'(t)=\frac{Q}{K^2}>0$. A local upper support is
$$
 y_E(\xi(\tau))=\frac{Q}{K}p(h)+2\Vol(E_h)-4\pi(\tau+\delta\cot D),
$$
with equality to $y$ at $\tau=t$. The term $-2p(h)$ from
$\frac{\mathrm d}{\mathrm d\tau}\frac{Q}{K}
=-2+\cos(2D)\frac{Q}{K^2}$ cancels the volume derivative. Using
\eqref{eq:tubeode} gives
\begin{align*}
 \frac{\mathrm dy_E}{\mathrm d\xi}
 &=\cos(2D)p(h)+Kp'(h)-4\pi\cos^2D,\\
 \frac{\mathrm d^2 y_E}{\mathrm d\xi^2}
 &=\frac{K^3}{Q}\big(p''(h)+4p(h)-8\pi\big)
 =\frac{4\pi K^3}{Q}\big(\chi(\partial E)-2\big)\le0 .
\end{align*}
The sign follows from connectedness and orientability of $\partial E$.

These local upper supports imply concavity on $[\xi(0),\infty)$.
Indeed, if $y$ lies strictly below a chord $l$ at some point of $[a,b]$,
then $y-l-\eps(\xi-a)(\xi-b)$ has a negative minimum in $(a,b)$ for
small $\eps>0$. Replacing $y$ by its local upper support there preserves
this minimum, contrary to the strictly negative second derivative of
$y_E-l-\eps(\xi-a)(\xi-b)$. No uniform tube radius is required.

\step{3}
As $t\uparrow T$, $\xi(t)\to\infty$ and
$\frac{Q}{K}=\delta\cot D+(1+\delta)\tan D$. The endpoint limit of
$F$ gives $\lim_{\xi\to\infty}\frac{y(\xi)}{\xi}=0$, since both
$\frac{Q}{K\xi}$ and $\frac{\delta\cot D}{\xi}$ tend to one.
A negative chord slope would bound all subsequent chord slopes
above by the same negative number. Thus $y$ is nondecreasing, and every
right upper support at zero time has nonnegative derivative. In view
of \eqref{eq:tube} this says
$$
 \cos(2T)P(E)+\sin T\cos T\int_{\partial E}H_E\dd A\ge4\pi\cos^2T .
$$
Substituting $T=\frac{\pi}{2}-r$ proves \eqref{eq:tangent}.
\end{proof}

\section{Two vector fields for the area comparison}\label{sec:field}

Fix an initial minimizer $E$ from Proposition~\ref{prop:pressure}. Put
$$
 b=\frac{\lambda(0)}{2},\quad k=\cot(2r),\quad
 \Sigma=S\setminus\partial E,\quad \Gamma=\partial E\setminus S,\quad
 L=\frac{1}{2}\int_\Sigma|H|\dd A .
$$
Minimality against $\Omega$ gives $P(E)\le A$. On the contact set
the normals agree and $H_E=H$ almost everywhere, while $H_E=-2b$
on $\Gamma$. By \eqref{eq:tangent},
\begin{align}
 M&\ge\int_{\partial E}H_E\dd A+2L+2b|\Gamma|\notag\\
 &\ge4\pi\tan r+2k A+2\big(L+(k+b)|\Gamma|-k|\Sigma|\big).
 \label{eq:transfer}
\end{align}
Since $|\Sigma|-|\Gamma|=A-P(E)\ge0$, the last parenthesis is
nonnegative for $k\le0$. For $k>0$ we need
\begin{equation}\label{eq:cost}
 k|\Sigma|\le L+(k+b)|\Gamma| .
\end{equation}
Subtract the tangential divergence formulas on the two closed surfaces.
For a Lipschitz field $Y$ tangent to $\Sp^3$ this gives
\begin{equation}\label{eq:subtract}
 \int_\Sigma\divg_S Y\dd A
 =\int_\Sigma H\langle Y,\nu\rangle\dd A+
 \int_\Gamma\big(\divg_{\partial E}Y+2b\langle Y,\nu_E\rangle\big)\dd A .
\end{equation}
Indeed, decompose $Y$ into tangential and normal parts on each surface.
The tangential part has integral divergence zero by integration by parts
in charts. On the contact set, locality of weak derivatives for the two
graph restrictions gives equality of the tangential divergences almost
everywhere. This avoids any boundary integrals along the contact set.

Suppose $0<r<\frac{\pi}{4}$. Let $o,R$ be a circumcenter and the
circumradius of $\overline\Omega$, with $R<\frac{\pi}{2}$ by compact
containment in the hemisphere. Write $u(x)=x\cdot o$, $c=\cos R$ and
$$
 c_0=\frac{k\sqrt{1+b^2}}{k+b},\qquad 2d=\diam\overline\Omega,\qquad
 \alpha=\max\{0,-\cos(2d)\},\qquad m=1-\alpha .
$$
Spherical distance gives $0<d<\frac{\pi}{2}$ and hence $m>0$.

\begin{lemma}\label{lem:tests}
If $c\ge c_0$ then \eqref{eq:cost} holds. If $c<c_0$, set
$$
 D_1=\frac{\alpha}{m^2},\qquad U=1-\frac{c_0^2}{m^2},\qquad
 W=c_0+\frac{\alpha+c_0^2}{m}+D_1 .
$$
A sufficient condition for \eqref{eq:cost} in this case is
\begin{equation}\label{eq:angular}
 (k+b)U\ge k(1+D_1+2bW).
\end{equation}
\end{lemma}

\begin{proof}
For $Y=-\nabla u$, we have $\nabla Y=uI$ and $|Y|=\sqrt{1-u^2}$.
On $\Sigma$ we have $u\ge c$ and on $\Gamma$ we use
$u+b\sqrt{1-u^2}\le\sqrt{1+b^2}$. Hence \eqref{eq:subtract} yields
$$
 c|\Sigma|\le\sin R\,L+\sqrt{1+b^2}|\Gamma|.
$$
The identity $(1+k^2)(1+b^2)-(k+b)^2=(1-kb)^2$ gives
$c_0\ge\frac{k}{\sqrt{1+k^2}}=\cos(2r)$. Thus $c\ge c_0$ implies both
$k\sin R\le c$ and $k\sqrt{1+b^2}\le(k+b)c$, proving the first assertion.

Suppose $c<c_0$. We average fields based at the contact points of
the smallest enclosing ball.

\firststep
Write $y_i=co+\sin R\,e_i$ with weights from \eqref{eq:balance}.
The symmetric operator $B=\sum_i\omega_i y_i\otimes y_i$ satisfies
$Bo=c^2o$. For a unit eigenvector $v\perp o$ of eigenvalue $\mu>0$
put $a_i=v\cdot y_i$. As $\sum_i\omega_i a_i^2=\mu$ and $\sum_i\omega_i a_i=0$, we have
$$
 \mu a_i=\sum_j\omega_j(y_i\cdot y_j+\alpha)a_j .
$$
Since $y_i\cdot y_j\ge\cos(2d)$, the matrix on the right is
nonnegative. Each row sums to $y_i\cdot(co)+\alpha=c^2+\alpha$. Taking a row of maximal $|a_i|$
gives $\mu\le c^2+\alpha$. For each unit $v\in\R^4$ we conclude that
\begin{equation}\label{eq:cov}
 v\cdot Bv\le c^2+\alpha\big(1-(v\cdot o)^2\big).
\end{equation}

\step{2}
For $a\in\Sp^3$, $0\le\eta<1$ and $z=x\cdot a$ put
$$
 Y_{a,\eta}=-\frac{\nabla z}{1+\max\{z,-\eta\}} .
$$
On a surface with normal $n$, the identities $\nabla^2z=-zg$ and
$|\nabla_{\rm tan}z|^2=1-z^2-(n\cdot a)^2$ yield almost everywhere
$$
 \divg_{\rm tan}Y_{a,\eta}=
 \begin{cases}
  1-\frac{(n\cdot a)^2}{(1+z)^2},&z\ge-\eta,\\
  \frac{2z}{1-\eta},&z<-\eta .
 \end{cases}
$$
On $\{z=-\eta\}$ the tangential gradient vanishes almost everywhere,
and substituting $(n\cdot a)^2=1-\eta^2$ yields agreement. Both are at most one. Take
$$
 Y_0=\sum_i\omega_iY_{y_i,\alpha},\qquad Y=Y_0+D_1Y_{o,0}.
$$
On $\Sigma$, $x\cdot y_i\ge\cos(2d)\ge-\alpha$ and $u>0$. By
\eqref{eq:cov},
\begin{align*}
 \divg_S Y_0&\ge1-\frac{c^2+\alpha(1-(\nu\cdot o)^2)}{m^2},\\
 D_1\divg_S Y_{o,0}&\ge D_1\big(1-(\nu\cdot o)^2\big).
\end{align*}
Thus $\divg_S Y\ge U$ on $\Sigma$, while
$\divg_{\partial E}Y\le1+D_1$ on $\Gamma$.

\step{3}
Set $m_i=\max\{x\cdot y_i,-\alpha\}$, so $|m_i|\le|x\cdot y_i|$.
For each unit $v\in T_x\Sp^3$, use $\sum_i\omega_i y_i=co$ and
Cauchy--Schwarz to find
$$
 |\langle Y_0+c\nabla u,v\rangle|
 =\left|\sum_i\omega_i\frac{m_i}{1+m_i}(y_i\cdot v)\right|
 \le\frac{\sqrt{(x\cdot Bx)(v\cdot Bv)}}{m}
 \le\frac{c^2+\alpha}{m}.
$$
Since $|Y_{o,0}|\le1$, we have $|Y|\le W$ on the whole sphere.
Substitution in \eqref{eq:subtract} yields
$$
 U|\Sigma|\le2WL+(1+D_1+2bW)|\Gamma|.
$$
As $U\le1+D_1$, condition \eqref{eq:angular} also gives
$bU\ge2kbW$. Thus $U\ge2kW>0$. Multiply the last displayed inequality
by $\frac{k}{U}$ and apply both coefficient bounds to get \eqref{eq:cost}.
\end{proof}

\section{Symmetrization along a diameter}\label{sec:meridian}

We need a bound for $d$ in terms of $r$ when $T>\frac{\pi}{4}$.
Fix $\frac{\pi}{4}<t<T$ and take orthonormal coordinates
$(x_0,x_1,x_2,x_3)$ in $\R^4$ in which a diameter pair of
$\overline\Omega$ is $p(\pm d)$, where $p(s)=(\cos s,\sin s,0,0)$.
Consider the open neighborhood of the intervening segment
$$
 C_t=\bigcup_{-d\le s\le d}B_t(p(s)).
$$

\subsection{From a diameter pair to a segment}

By \eqref{eq:time}, $O_t$ has a superset $G$ of volume at most $\pi^2$
and perimeter less than $4\pi$. With $\pi_1(x)=x_1$, maximize
$\int_F x_0\dd V$ subject to
$$
 (\pi_1)_\#(\one_F\dd V)=(\pi_1)_\#(\one_G\dd V),\qquad P(F)\le P(G).
$$
The first condition is closed in $L^1$, as is seen by testing against
continuous functions of $x_1$. Thus a maximizer exists by $BV$ compactness.
Reflections with $n_1=0$ preserve $\pi_1$. By Section~\ref{sec:hull},
on every latitude $x_1=\tau$, $|\tau|<1$, the density-one representative
of the maximizer is ordered by increasing $x_0$. Its section is therefore
a cap about the point of largest $x_0$, up to the bounding circle,
allowing the empty and full caps. Coarea gives the pushforward density
$\frac{\HH^2(F\cap\{x_1=\tau\})}{\sqrt{1-\tau^2}}$. Hence the sections
of $F$ and $G$ have equal area for almost every $\tau$.

For fixed $s\in[-d,d]$, connectedness gives $y\in\overline\Omega$
with $y_1=\sin s$. As $B_t(y)\subset O_t$, the corresponding areas
of $G$ dominate those of this ball almost everywhere. Rotate $y$ to
$p(s)$ preserving $x_1$. On each latitude the slice of $B_t(p(s))$
is given by
$$
 x_0>\frac{\cos t-x_1\sin s}{\cos s}.
$$
The rotated slices are concentric with those of $F$ and have no
greater area for almost every $\tau$. Thus $B_t(p(s))\subset F$ up
to a null set by coarea. Take the union over a countable dense
set of $s$ to obtain $C_t$ up to a null set, since the balls are open.
In particular $C_t$ satisfies the hypothesis of Lemma~\ref{lem:hull}.

\subsection{The symmetric minimizer}

Apply \eqref{eq:hull} to $C_t$ with $\lambda=0$, retaining only the
obstacle and volume constraints. Among perimeter minimizers choose
$G_t$ maximizing $\int_{G_t}x_0\dd V$. This is possible by compactness,
and
\begin{equation}\label{eq:strictarea}
 P(G_t)<4\pi,\qquad\Vol(G_t)<\pi^2 .
\end{equation}
Off two orthogonal great circles use coordinates
$$
 x=(\cos\sigma\cos s,\cos\sigma\sin s,\sin\sigma\,\eta),
 \qquad 0<\sigma<\frac{\pi}{2},\quad -\pi<s\le\pi,\quad\eta\in\Sp^1 .
$$
The axis is $\sigma=0$, and the coordinate $s$ degenerates at
$\sigma=\frac{\pi}{2}$. Maximizing the scalar product with $p(\tau)$
over $|\tau|\le d$ gives
\begin{equation}\label{eq:obstacle}
 x\in C_t\quad\Longleftrightarrow\quad
 \cos\sigma\cos\big((|s|-d)_+\big)>\cos t .
\end{equation}
The obstacle is ordered by $x_0$ both on each fixed $x_1$ latitude
and on each circle with $(x_2,x_3)$ fixed. Thus polarizations with
$n_0>0$ and either $n_1=0$ or $n_2=n_3=0$ preserve the obstacle
constraint. The polarized set is again a minimizer, so $G_t$ has the
same two orderings.

Take limits as $n_0\downarrow0$, first with $n_1=0$ and then with
$n_2=n_3=0$. Both signs of each limiting normal occur. The reflected
indicators converge in $L^1$ by continuity of the orthogonal group
action, and the half-space indicators converge almost everywhere.
The two opposite inequalities therefore give reflection invariance up
to null sets, hence pointwise for the density-one representative.
Thus $G_t$ is invariant under rotations in $(x_2,x_3)$ and reflection
across $x_1=0$. Its angular slices are intervals about $s=0$,
possibly empty or full.

\begin{lemma}\label{lem:profile}
In the orbit coordinates $(\sigma,s)$ the half of $\partial G_t$ with
$x_1\ge0$ is represented by an arc from the axis to $(\sigma_m,0)$,
where $t\le\sigma_m<\frac{\pi}{2}$. Along the arc, $\sigma$ is
nondecreasing and $s$ is nonincreasing. In particular
\begin{equation}\label{eq:profile}
 s\ge d+\arccos\frac{\cos t}{\cos\sigma}\qquad (0\le\sigma<t).
\end{equation}
\end{lemma}

\begin{proof}
The point $p(0)$ is in $G_t$, whereas $p(\pi)$ is outside its closure.
If $p(\pi)$ were interior, the ordering at $x_1=0$ would put that
whole great two-sphere inside $G_t$. But the nonempty connected exterior meets $x_1=0$ by reflection
symmetry. At a boundary point $p(\pi)$ the outward normal would have to be fixed
by all the rotations and the reflection, which is impossible.

The quotient of $\partial G_t$ by the rotations is a compact connected
arc. Indeed off the axis the orbit coordinates $(x_0,x_1)$ remain
valid even at $(0,0)$. For $z=(x_0,x_1)$, $|z|<1$, fix $\eta$ and
take the section $z\mapsto(z,\sqrt{1-|z|^2}\,\eta)$. A nonzero orbit
tangent is tangent to the boundary and transverse to the section,
so the intersection is regular. At an axis boundary point rotational
invariance forces the normal along the axis circle. The boundary is
locally a rotational graph of $s$ over $(x_2,x_3)$ and the quotient
is a half interval. Both axis semicircles from $p(0)$ to $p(\pi)$
meet the boundary. Thus this compact connected one-manifold with
boundary is an interval with one endpoint on each semicircle.
The reflection interchanges the endpoints, hence induces a strictly
decreasing involution of the interval. Its unique fixed orbit is the
only one with $x_1=0$.

Starting at the positive tip, traverse the half-arc in $x_1>0$ toward
that orbit. Primes denote arclength derivatives for
$\mathrm d\sigma^2+\cos^2\sigma\,\mathrm ds^2$. At the tip
$\sigma'=1$ by differentiability of the rotational graph. The outer
normal points along increasing $s$ there, because the axis interval
inside $G_t$ contains $p(0)$. By continuation,
\begin{equation}\label{eq:meridiannormal}
 \nu_{G_t}=-\cos\sigma\,s'e_\sigma+\sigma'e_s,\qquad
 e_\sigma=\partial_\sigma,\quad e_s=\frac{\partial_s}{\cos\sigma}.
\end{equation}
The angular ordering implies $\langle\nu_{G_t},\partial_s\rangle\ge0$
and hence $\sigma'\ge0$. Otherwise increasing $s$ would give entry
from the exterior. Write $\sigma_m$ for the height at the fixed orbit.
Each rotation orbit has length $2\pi\sin\sigma$. Reflection doubles
the area swept out by the half-arc, so
$$
 \frac{P(G_t)}{4\pi}=\int_{\rm arc}\sin\sigma\dd l
 \ge\int_{\rm arc}\sin\sigma\,\sigma'\dd l=1-\cos\sigma_m .
$$
If $\sigma_m=\frac{\pi}{2}$, integrate first along compact subarcs
and pass to the limit. The lower bound would be one, contrary to
\eqref{eq:strictarea}. Thus the angular coordinate remains regular
up to the fixed orbit.

On an open interval of the arc lying outside $\overline{C_t}$,
compactly supported variations of either sign are admissible for small
parameters by \eqref{eq:strictarea}. The meridian is stationary for
$\int\sin\sigma\dd l$. In a parameter $\tau$ the integrand
$\sin\sigma\sqrt{(\partial_\tau\sigma)^2+\cos^2\sigma\,(\partial_\tau s)^2}$
is independent of $s$, so its momentum in $s$ is constant. In arclength
coordinates this says $\sin\sigma\cos^2\sigma\,s'$ is constant.

At the axis this quantity tends to zero since $|\cos\sigma\,s'|\le1$.
At any positive-height contact
the outer normal agrees with that of the obstacle. The latter has
$e_\sigma$ component one on the cylinder and
$\frac{\sin\sigma\cos(s-d)}{\sin t}$ on the end cap, with agreement at
the seam. By \eqref{eq:meridiannormal}, $s'\le0$ at each contact.
The initial endpoint of each maximal free interval is a contact or
the axis. By continuity the constant there is nonpositive. This proves
$s'\le0$ throughout the open arc, even if the contacts accumulate.
The initial angle lies in $(0,\pi)$. The final angle must be zero,
since $s$ decreases weakly and $x_1=\cos\sigma_m\sin s=0$ there. Since the boundary lies outside $C_t$,
\eqref{eq:obstacle} gives $\sigma_m\ge t$. For $\sigma<t$, it gives
$s>d$ and $\cos(s-d)\le\frac{\cos t}{\cos\sigma}$, proving
\eqref{eq:profile}.
\end{proof}

\section{A diameter bound from the area of the enclosure}\label{sec:diam}

The angular coordinate of the meridian is controlled by the obstacle
only below height $t$. We integrate a one-form whose angular coefficient
is constant above a suitable lower height. After integration by parts,
only the controlled part of the angle enters the estimate.

\begin{lemma}\label{lem:identity}
With $\sigma_m$ as in Lemma~\ref{lem:profile}, let
$\rho=\frac{\pi}{2}-t$, $a=\frac{\pi}{2}-\sigma_m$ and
$\ell=\sin a\cos a$. Then $0<a\le\rho<\frac{\pi}{4}$ and
\begin{equation}\label{eq:joint}
 d+\frac{4\pi-P(G_t)}{4\pi\ell}
 \le\tan a+\int_a^\rho\frac{2\dd s}{1+\sqrt{1-\frac{\sin(2a)}{\sin(2s)}}}.
\end{equation}
\end{lemma}
\begin{proof}
Since $t>\frac{\pi}{4}$, the function $\sin\sigma\cos\sigma$
decreases from $t$ to $\sigma_m$. In particular,
$\ell\le\sin t\cos t$. With $q=\tan\rho=\cot t$ choose
$\theta\in(0,t]$ by $q\sin^2\theta=\ell$. Define
$$
 w(\sigma)=\min\{q\sin^2\sigma,\ell\},\qquad
 J(\sigma)=\sqrt{\sin^2\sigma\cos^2\sigma-w(\sigma)^2}.
$$
Indeed $q\sin^2\sigma\le\sin\sigma\cos\sigma$ up to $t$, and
$\sin\sigma\cos\sigma\ge\ell$ from $t$ to $\sigma_m$. By
Cauchy--Schwarz in the meridian metric,
$$
 \sin\sigma\dd l\ge\frac{J(\sigma)}{\cos\sigma}\dd\sigma-w(\sigma)\dd s .
$$
Indeed $(\frac{J}{\cos\sigma})^2+(\frac{w}{\cos\sigma})^2=\sin^2\sigma$.
Along the arc, $w$ is absolutely continuous and nondecreasing.
It vanishes at the axis and $s$ vanishes at the other endpoint, so
$-\int w\dd s=\int s\dd w$. For $0<\beta<\frac{\pi}{2}$ and
$0\le\sigma\le\frac{\pi}{2}-\beta$, define
$$
 U(\beta,\sigma)=\arccos\frac{\sin\beta}{\cos\sigma},\qquad
 v(\beta,\sigma)=\sqrt{1-\frac{\sin^2\sigma}{\cos^2\beta}}.
$$
The measure $\dd w$ is concentrated on $\{\sigma<\theta\}$, where
$s\ge d+U(\rho,\sigma)$ by \eqref{eq:profile}. Changing variable from
arclength to the nondecreasing height gives
\begin{equation}\label{eq:calib}
 \frac{P(G_t)}{4\pi}\ge
 \int_0^{\sigma_m}\frac{J(\sigma)}{\cos\sigma}\dd\sigma
 +\int_0^\theta(d+U(\rho,\sigma))\dd(q\sin^2\sigma).
\end{equation}
This substitution follows by integrating primitives in $\sigma$,
so no strict monotonicity is required. On $[0,\theta)$,
$J(\sigma)=\sin\sigma\,v(\rho,\sigma)$ and
$U_\sigma(\rho,\sigma)=-\frac{q\tan\sigma}{v(\rho,\sigma)}$.
Thus
$$
 \frac{J}{\cos\sigma}-q\sin^2\sigma\,U_\sigma
 =\frac{\sin\sigma\cos\sigma}{v}
 =\partial_\sigma\big(\cos^2\rho(1-v)\big).
$$
Here $v$ and $U$ are evaluated at $(\rho,\sigma)$. If $\theta=t$,
$v^2$ has a simple zero at $t$, so $\frac{1}{v}$ is integrable.
Integration by parts up to $\theta$ is justified by taking the limit
from below. The upper endpoint term is $\ell(d+U(\rho,\theta))$.

Keeping $\ell$ fixed, put $\theta(\beta)=\arcsin\sqrt{\ell\cot\beta}$
for $a\le\beta\le\rho$. Since $\ell\le\sin\beta\cos\beta$,
$\theta\le\theta(\beta)\le\frac{\pi}{2}-\beta$ and
$\theta(\rho)=\theta$. By \eqref{eq:calib},
$\frac{P(G_t)}{4\pi}\ge\ell d+I(\rho)$, where
\begin{align*}
 I(\beta)={}&\cos^2\beta\big(1-v(\beta,\theta(\beta))\big)
 +\ell U(\beta,\theta(\beta))\\
 &+\int_{\theta(\beta)}^{\sigma_m}
 \frac{\sqrt{\sin^2\sigma\cos^2\sigma-\ell^2}}{\cos\sigma}\dd\sigma .
\end{align*}
For $\beta>a$ the coefficient of $\theta'(\beta)$ is zero. Indeed
at $\sigma=\theta(\beta)$ we have $\tan\beta\sin^2\sigma=\ell$, and
the preceding derivative identity reads
$$
 \partial_\sigma\big[\cos^2\beta(1-v)+\ell U\big]
 =\frac{\sqrt{\sin^2\sigma\cos^2\sigma-\ell^2}}{\cos\sigma}.
$$
Writing $v=v(\beta,\theta(\beta))=\sqrt{1-\frac{\sin(2a)}{\sin(2\beta)}}$,
we obtain by partial differentiation in $\beta$
$$
 I'(\beta)=-2\sin\beta\cos\beta(1-v)+\frac{\ell}{v}-\frac{\ell}{v}
 =-\frac{2\ell}{1+v}.
$$
At $\beta=a$ the integration interval collapses, $U=v=0$ and
$I(a)=\cos^2 a$. The bounded derivative and continuity give
$I(\rho)=I(a)-\int_a^\rho\frac{2\ell}{1+v(\beta,\theta(\beta))}\dd\beta$.
This includes $a=\rho$. Since $\frac{1-I(a)}{\ell}=\tan a$,
rearranging gives \eqref{eq:joint}.
\end{proof}

\begin{proposition}\label{prop:diam}
If $S$ is connected, $A<4\pi$ and $T>\frac{\pi}{4}$, then
\begin{equation}\label{eq:diam}
 \sin^2d\le\frac{3}{2}\sin^2r .
\end{equation}
\end{proposition}
\begin{proof}
For each $\frac{\pi}{4}<t<T$ we will prove
$d<\arcsin(\sqrt{\frac{3}{2}}\sin\rho)$ with $\rho$ as in
Lemma~\ref{lem:identity}.

\firststep
Suppose $a<\rho$.
Set
$$
 y=\frac{\sin(2a)}{\sin(2\rho)},\qquad
 v_*=\sqrt{1-y},\qquad f(v)=1+\frac{1}{1+v}-\frac{v}{3}.
$$
Since the sine is concave on $[2a,2\rho]$, for $s=a+(\rho-a)\tau$
with $0\le\tau\le1$ we have
$$
 \frac{\sin(2s)}{\sin(2\rho)}\ge z:=y+(1-y)\tau,\qquad
 \sqrt{1-\frac{\sin(2a)}{\sin(2s)}}\ge v_*\sqrt{\frac{\tau}{z}}.
$$
Rationalizing the denominator and using
$\sqrt z\ge y+(1-y)\sqrt\tau$, we obtain
\begin{align*}
 \frac{1}{\rho-a}\int_a^\rho\frac{2\dd s}{1+\sqrt{1-\frac{\sin(2a)}{\sin(2s)}}}
 &\le\int_0^1\frac{2\dd\tau}{1+v_*\sqrt{\frac{\tau}{z}}}
 =\frac{2}{y}\int_0^1(z-v_*\sqrt{\tau z})\dd\tau\\
 &\le\frac{1+y-v_*(1+\frac{y}{3})}{y}=f(v_*).
\end{align*}
Indeed $\int_0^1\sqrt{\tau z}\dd\tau\ge\frac{2y}{3}+\frac{1-y}{2}$.
Since $P(G_t)<4\pi$, we have $d<\tan a+(\rho-a)f(v_*)$.
When $a=\rho$, \eqref{eq:joint} gives the same strict bound $d<\tan a$
by \eqref{eq:strictarea}.

\step{2}
Fix $u=\frac{a}{\rho}\in(0,1]$ and put $\rho_0=\frac{\pi}{4}$.
For $0\le h\le \rho_0^2$ define, by continuity at zero,
$$
 g(u,h)=\frac{\sin(2u\sqrt h)}{\sin(2\sqrt h)},\qquad
 F_u(h)=\frac{\tan(u\sqrt h)}{\sqrt h}
 +(1-u)f\left(\sqrt{1-g(u,h)}\right).
$$
Then $\frac{d}{\rho}<F_u(\rho^2)$. We show that $F_u$ is convex.
As a function of $u\in[0,1]$, $g$ satisfies, for
$\mathcal L_h=-\partial_u^2-4h$,
$$
 \mathcal L_h g=0,\quad g(0,h)=0,\quad g(1,h)=1,\qquad
 \mathcal L_h g_h=4g,\quad\mathcal L_h g_{hh}=8g_h.
$$
The derivatives in $h$ exist up to zero by the power series for
$\frac{\sin z}{z}$. Both have zero boundary values in $u$. For
$\phi(u)=\cos(2\sqrt h(u-\frac{1}{2}))>0$, we have
$\mathcal L_h\phi=0$ and
$$
 -\left(\phi^2\left(\frac{w}{\phi}\right)'\right)'=\phi\,\mathcal L_h w .
$$
If $\mathcal L_h w\ge0$ and $w$ has zero boundary values, the weighted
derivative is nonincreasing, so $\frac{w}{\phi}$ cannot take negative
values. Applying this twice gives $g_h,g_{hh}\ge0$. Moreover,
$$
 \frac{\tan(u\sqrt h)}{\sqrt h}=2u\int_0^1g(\tau,u^2h)\dd\tau .
$$
The first term of $F_u$ is therefore convex. The function
$\sqrt{1-g(u,h)}$ is concave in $h$, and $f$ is decreasing and convex.
Thus $f(\sqrt{1-g})$ is convex as well.

\step{3}
We claim $F_u(0)\le\frac{6}{5}$ and
$F_u(\rho_0^2)\le\frac{32}{25}$. If $u=1$ the first bound is immediate.
For $v=\sqrt{1-u}>0$ the arithmetic-geometric
mean inequality gives
$$
 \frac{1}{5v^2}+\frac{v^2}{3}+\frac{1}{5v}+\frac{v}{3}
 \ge\frac{4}{\sqrt{15}}>1.
$$
Divide by $1+v$ to get
$F_u(0)=1+v^2(\frac{1}{1+v}-\frac{v}{3})\le\frac{6}{5}$.

At the other endpoint put $w=(1-u)\rho_0$. Since $g(u,\rho_0^2)=\cos(2w)$,
$$
 \rho_0 F_u(\rho_0^2)=1-\frac{2\tan w}{1+\tan w}+w f(\sqrt2\sin w).
$$
For $0\le w\le \rho_0$,
$$
 \tan w\ge\frac{w}{1-\frac{w^2}{3}},\qquad
 \sqrt2\sin w\ge\frac{21w}{15+2w}.
$$
For the first bound, $(1-\frac{w^2}{3})\sin w-w\cos w$ vanishes at
zero and has derivative $\frac{w}{3}(\sin w-w\cos w)\ge0$. For the
second, $\frac{\sqrt2\sin w}{w}=\sqrt2\int_0^1\cos(\tau w)\dd\tau$
is concave, while $\frac{21}{15+2w}$ is convex. The endpoint checks
are $\sqrt2\ge\frac{7}{5}$ and $19\rho_0\le15$. Consequently
\begin{align*}
 \rho_0 F_u(\rho_0^2)-1
 &\le-\frac{2w}{1+w-\frac{w^2}{3}}+w f\left(\frac{21w}{15+2w}\right)\\
 &=\frac{3w^2(30-23w-221w^2+37w^3)}
 {(15+2w)(15+23w)(3+3w-w^2)}.
\end{align*}
The convex quadratic $37w^2-w-23$ is negative at both ends of
$[0,\frac{4}{5}]$, which contains $[0,\rho_0]$. Thus the polynomial in
parentheses is at most $30-220w^2$. The denominator is at least $675$.
Taking the positive part and completing the square gives
$$
 \rho_0 F_u(\rho_0^2)-1\le\frac{w^2(30-220w^2)_+}{225}\le\frac{1}{220}.
$$
Since $1+\frac{1}{220}<\frac{32}{25}\rho_0$, the claim follows.
The bounds $\frac{157}{50}<\pi<\frac{22}{7}$ suffice here.

\step{4}
By convexity $\frac{d}{\rho}<\frac{6}{5}+\frac{2\rho^2}{25\rho_0^2}$.
Set $B(\rho)=\arcsin(\sqrt{\frac{3}{2}}\sin\rho)$. Since
$\tan\rho\ge\rho$ and $(1-z)^{-\frac{1}{2}}\ge1+\frac{z}{2}$ for
$0\le z<1$, differentiation and integration from zero give
$$
 B'(\rho)=\frac{\sqrt{\frac{3}{2}}}{\sqrt{1-\frac{1}{2}\tan^2\rho}}
 \ge\sqrt{\frac{3}{2}}\left(1+\frac{\rho^2}{4}\right),\qquad
 \frac{B(\rho)}{\rho}\ge\sqrt{\frac{3}{2}}\left(1+\frac{\rho^2}{12}\right).
$$
The affine upper bound for $\frac{d}{\rho}$ in $\rho^2$ lies below
this affine lower bound at both endpoints, since
$\frac{6}{5}<\sqrt{\frac{3}{2}}$ and
$\frac{32}{25}<\sqrt{\frac{3}{2}}(1+\frac{\rho_0^2}{12})$.
For the latter it suffices that $\rho_0>\frac{3}{4}$.
Consequently $0<d<B(\rho)<\frac{\pi}{2}$. Taking sines and letting
$t\uparrow T$ gives \eqref{eq:diam} since $\rho\downarrow r$.
\end{proof}

\section{Proof of Theorem~\ref{th:sph}}\label{sec:conclusion}
  In this part, we prove the spherical inequality, Theorem~\ref{th:sph} in four steps.
  
\begin{proof}[Proof of Theorem~\ref{th:sph}]
Suppose first that $S$ is connected. Since $\overline\Omega\subset\Sp^3_+$,
the first variation along $-\nabla x_4$ gives
$M\ge2\int_S x_4\dd A>0$. Thus \eqref{eq:main} is strict when
$A\ge4\pi$. For $A<4\pi$ take $T,r$ from \eqref{eq:time}.
By \eqref{eq:transfer} it remains to prove \eqref{eq:cost} for
$0<r<\frac{\pi}{4}$.

\firststep
Put $x=\tan^2 r$. From \eqref{eq:lambda} and
the definitions in Section~\ref{sec:field},
$$
 b=\frac{16\sqrt x}{23+7x},\qquad k=\frac{1-x}{2\sqrt x},\qquad
 c_0=\frac{(1-x)\sqrt{(23+7x)^2+256x}}{(1+x)(23-7x)} .
$$
For $0<x\le\frac{1}{2}$ use \eqref{eq:jung} and \eqref{eq:diam} to get
$$
 1-c^2\le\frac{3}{2}\sin^2d\le\frac{9x}{4(1+x)}\le1-c_0^2 .
$$
Indeed, multiplying $1-c_0^2-\frac{9x}{4(1+x)}$ by
$\frac{4(1+x)^2(23-7x)^2}{x}$ gives
$(1+x)(103+82x-441x^2)$. The concave quadratic has values $103$ and $\frac{135}{4}$ at the
two endpoints. Hence $c\ge c_0$ and Lemma~\ref{lem:tests} applies.

This comparison explains the choice $\delta=\frac{7}{16}$ in
\eqref{eq:lambda}. For general $\delta>0$ we would have
$b=\frac{\sqrt{x}}{1+\delta+\delta x}$ and
$$
 \lim_{x\downarrow0}\frac{1-c_0^2}{x}
 =\frac{4}{1+\delta}-\frac{1}{(1+\delta)^2}.
$$
For the comparison with $\frac{9x}{4(1+x)}$ this limit must be at
least $\frac{9}{4}$, which gives $9\delta^2+2\delta\le3$. The uniform
upper bound for $\lambda$ in the proof of Proposition~\ref{prop:pressure}
is below $\frac{4}{\pi}$ precisely when $16\delta(1+\delta)>\pi^2$.
The value $\frac{7}{16}$ satisfies both conditions.

\step{2}
Suppose $\frac{1}{2}\le x<1$ and $c<c_0$. Set $z=2x-1\in[0,1)$.
In \eqref{eq:angular} we may use the bounds
$$
 m=\min\{1,2-2\sin^2d\}\ge n:=\frac{2-x}{1+x}=\frac{3-z}{3+z},
 \qquad c_0\le C:=\frac{4-3z}{8}.
$$
The first is a consequence of Proposition~\ref{prop:diam}. For the second, use
\begin{align*}
 (23+12x)^2-(23+7x)^2-256x&=x(95x-26)\ge0,\\
 8C(1+x)(23-7x)-8(1-x)(23+12x)&=1+\frac{89z+14z^2+21z^3}{4}.
\end{align*}
In terms of $m$ we have
$D_1=\frac{1-m}{m^2}$ and $W=c_0-1+\frac{c_0^2}{m}+\frac{1}{m^2}$.
Decreasing $m$ to $n$ and increasing $c_0$ to $C$ can only decrease
the left side of \eqref{eq:angular} and increase the right side.
After cancellation of $k$ and multiplication by $n^2$, the desired
inequality is
$$
 b(n^2-C^2)\ge k(1-n+C^2)+2kb\big((C-1)n^2+1+C^2n\big).
$$
Multiply by $\frac{32x}{b}$ and use
$\frac{32xk}{b}=(1-x)(23+7x)$ and $64xk=32\sqrt{x}(1-x)$.
As $1-n^2+Cn^2+C^2n>0$, we may increase $32\sqrt x$ to $23+11z$,
since $(23+11z)^2-1024x=17-6z+121z^2>0$. It suffices to prove
\begin{align*}
 Q={}&32x(n^2-C^2)-(1-x)\big[(23+7x)(1-n+C^2)\\
 &\hspace{40mm}+(23+11z)\big((C-1)n^2+1+C^2n\big)\big]\ge0 .
\end{align*}
Substitute $x=\frac{1+z}{2}$, $n=\frac{3-z}{3+z}$ and $C=\frac{4-3z}{8}$.
Collecting powers of $z$ gives
$$
 256(3+z)^2Q=144+7128z+941z^2+18120z^3+z^4(4690-168z-135z^2)>0 .
$$
The final bracket is bounded below by $4387$ on $[0,1]$.
This proves \eqref{eq:angular}. If $c\ge c_0$ we use the first part of
Lemma~\ref{lem:tests} again. Thus for the whole range $0<r<\frac{\pi}{2}$,
including the case $k\le0$ of \eqref{eq:transfer},
$$
 M\ge4\pi\tan r+2A\cot(2r)
 =(4\pi-A)\tan r+A\cot r\ge2\sqrt{A(4\pi-A)} .
$$

\step{3}
For general $S$, project the hemisphere diffeomorphically onto $\R^3$
by $X\mapsto\frac{1}{X_4}(X_1,X_2,X_3)$. Each connected boundary
component maps to a compact embedded connected surface. The bounded
side has compact closure and pulls back to a smooth region compactly
contained in the hemisphere. Apply the connected result to these regions
individually, even if nested. Reversing the normal preserves $|H|$.
Thus $A=\sum_i A_i$ and $M=\sum_i M_i$ for their respective boundary
integrals. Expanding the squares gives
$$
 M^2+4A^2-16\pi A\ge\sum_{i<j}(2M_iM_j+8A_iA_j).
$$
The right side is strictly positive if there is more than one
component, since each $A_i>0$.

\step{4}
At equality the smooth surface minimizes $\frac{M^2}{A}+4A$ under
all sufficiently small admissible variations. Write $\mu=\frac{M}{A}>0$.
On any patch where $H\ne0$ choose the normal with mean curvature
$h=|H|>0$. Let $\phi$ be a smooth normal speed of compact support
in this patch. Extend it to an ambient deformation in a tube supported
away from the rest of the surface. On the support of $\phi$, $h$ has a positive
lower bound, so both signs of the variation preserve positivity there
for short time. Compact containment is also preserved. Consequently
$$
 A'=\int h\phi\dd A,\qquad
 M'=\int(h^2-|\II|^2-2)\phi\dd A ,
$$
using $h'=-\Delta_S\phi-(|\II|^2+2)\phi$. Stationarity says
$2\mu M'+(4-\mu^2)A'=0$. Thus pointwise on the patch,
$$
 2\mu(h^2-|\II|^2-2)+(4-\mu^2)h=0,\qquad
 (h-\mu)(\mu h+4)=2\mu|\mathring{\II}|^2 ,
$$
where $\mathring{\II}$ is the trace-free second fundamental form.
Thus $|H|\ge\mu$ wherever $H\ne0$. The set $\{H\ne0\}$ is nonempty
since $M>0$, and the positive lower bound makes it closed. Connectedness
gives $\{H\ne0\}=S$.

Since $\mu$ is the average of $|H|$, we have $|H|\equiv\mu$.
The pointwise equation then gives $\mathring{\II}=0$.
With the global normal $n$ for which the mean curvature is positive,
the Euclidean derivative satisfies
$\mathrm d n(v)=\nabla^{\Sp^3}_v n=\frac{\mu}{2}v$ for $v\in TS$.
Thus $a=n-\frac{\mu}{2}X$ is constant, $a\cdot X=-\frac{\mu}{2}$
and $|a|^2=1+\frac{\mu^2}{4}$. The intersection of this affine
hyperplane with $\Sp^3$ is a geodesic sphere. Its subset $S$ is open
by equality of dimensions and closed by compactness, hence fills the sphere. Only the
smaller ball side can be compactly contained in an open hemisphere.
The formulas in the introduction give equality for every such ball.
\end{proof}

\vspace{0.3cm}


\noindent\textbf{Data Availability Statement}
Data sharing is not applicable to this article because no datasets were generated or analyzed during the current study.

\noindent\textbf{Conflict of interest} The authors declare that they have no conflict of interest.

\noindent\textbf{Code availability}
Not applicable.

\smallskip
\noindent\textbf{AI Assistance Statement.}
ChatGPT was used interactively in the preparation and
revision of this manuscript. The authors take full responsibility
for the mathematical statements, proofs, and exposition.

\end{document}